\documentclass[11pt,a4paper]{article}
\usepackage[T1]{fontenc}
\usepackage[utf8]{inputenc}
\usepackage[english]{babel}
\usepackage{lmodern}
\usepackage{amsmath,amssymb,amsthm}
\usepackage{geometry}
\usepackage{enumitem}
\usepackage{microtype}
\usepackage[hidelinks,unicode]{hyperref}
\hypersetup{pdftitle={Harmonic functions on affine algebraic varieties: logarithmic growth and positive functions},pdfauthor={Flavio Mosca},pdfkeywords={harmonic functions, Liouville theorem, affine algebraic varieties, pluriharmonic functions, Martin boundary, minimal submanifolds}}
\newtheorem{teorema}{Theorem}[section]
\newtheorem{lemma}[teorema]{Lemma}
\newtheorem{prop}[teorema]{Proposition}
\newtheorem{cor}[teorema]{Corollary}
\newtheorem{teo}{Theorem}

\theoremstyle{definition}
\newtheorem{oss}[teorema]{Remark}
\newtheorem{es}[teorema]{Example}
\newcommand{\C}{\mathbb{C}}
\newcommand{\R}{\mathbb{R}}
\newcommand{\PP}{\mathbb{P}}
\newcommand{\dc}{d^{c}}
\newcommand{\Vb}{\overline{V}}
\DeclareMathOperator{\osc}{osc}
\DeclareMathOperator{\dist}{dist}
\DeclareMathOperator{\tr}{tr}
\DeclareMathOperator{\Hess}{Hess}
\title{Harmonic functions on affine algebraic varieties:\\ logarithmic growth and positive functions}
\author{Flavio Mosca}
\date{30 December 2026}
\begin{document}
\maketitle
\begin{abstract}
Let $V\subset\C^N$ be a smooth irreducible affine algebraic variety, with the induced Riemannian metric. We prove that, for a nonconstant harmonic function on $V$, the supremum of the absolute value over the points of $V$ at distance less than $r$ from the origin of $\C^N$ grows at least like $\log r$, that this threshold is optimal, and that every harmonic function of at most logarithmic growth is pluriharmonic. The space of these functions has dimension $1+b_1(V)-b_1(\Vb)$, where $b_1$ is the first Betti number and $\Vb$ is a smooth projective compactification of $V$ with a simple normal crossing divisor at infinity. We also prove that every harmonic function on $V$ bounded from below is constant; if $\dim_\C V\ge2$, the Martin boundary of $V$ is therefore a point. The results on minimal growth extend to irreducible affine varieties with isolated singularities, or with singular locus of complex codimension at least $3$, for functions that are bounded near the singular locus. No assumption is made on the tangent cone at infinity, which may be reducible or have components of multiplicity greater than one. The Ricci curvature of $V$ is nonpositive, and in general the Poincar\'e constants of the annuli are not uniform.
\end{abstract}


\setcounter{tocdepth}{2}
\tableofcontents

\section{Introduction}
Yau's theorem \cite{Yau} states that on a complete Riemannian manifold with nonnegative Ricci curvature positive harmonic functions are constant; by the gradient estimate of Cheng and Yau \cite{ChengYau}, so are harmonic functions of sublinear growth. Complex submanifolds of $\C^N$, with the induced metric, have instead nonpositive Ricci curvature, and these results do not apply, except in the flat case. They are, however, minimal submanifolds and, if they are algebraic, the volume of their intersections with balls has Euclidean growth. In this paper we study how slowly a nonconstant harmonic function on a smooth affine algebraic variety can grow, and we prove that positive harmonic functions are constant.

For bounded functions the result is known. Takegoshi \cite[Theorem 2]{Takegoshi} proved that a closed connected complex submanifold of $\C^N$ carries no nonconstant bounded harmonic functions, under an integral condition on the volume growth that is satisfied by algebraic varieties. For bounded holomorphic functions a theorem of the same type, valid also for singular analytic subsets, is due to Sibony and Wong \cite{SibonyWong}. Harmonic functions of polynomial growth of a given degree form a finite-dimensional space on every proper minimal submanifold with Euclidean volume growth, by a theorem of Colding and Minicozzi \cite{CM} (see also \cite[Corollary 2]{Li}); this result does not indicate what the minimal growth is. For smooth affine algebraic varieties, the present paper refines these results in three directions: in Takegoshi's theorem boundedness is replaced by growth slower than that of the logarithm, which is the optimal threshold (Theorem \ref{A}); for the space of harmonic functions of logarithmic growth, which is finite-dimensional by the theorem of Colding and Minicozzi, the dimension is computed (Theorem \ref{B}); finally, a bound from one side only is sufficient for the function to be constant (Theorem \ref{D}).

The harmonic functions considered are real valued. Let $V\subset\C^N$ be a smooth irreducible affine algebraic variety, let $\rho(x)=|x|$ be the Euclidean distance from the origin and, for a continuous function $u$ on $V$, let
\[
M_u(r)=\sup\{|u(x)|:\ x\in V,\ \rho(x)<r\}.
\]
\begin{teo}[Theorem \ref{A1}]\label{A}
Let $u$ be a harmonic function on $V$.
\begin{enumerate}[label=(\roman*),nosep]
\item If $\liminf_{r\to\infty}M_u(r)/\log r<\infty$, then $u$ is pluriharmonic.
\item If $\liminf_{r\to\infty}M_u(r)/\log r=0$, then $u$ is constant.
\end{enumerate}
\end{teo}
A function is pluriharmonic if it is locally the real part of a holomorphic function. The threshold in (ii) is optimal in the class of affine varieties: on $\{xy=1\}\subset\C^2$ the function $\log|x|$ is harmonic and has logarithmic growth. On $\C^N$, by contrast, a nonconstant harmonic function grows at least linearly; on an affine variety logarithmic growth may occur when the cohomology classes of the components of the divisor at infinity of a compactification satisfy a linear relation. Part (i) reduces the study of the functions with this growth to that of pluriharmonic functions, and the dimension of their space is expressed in terms of the topology. We denote by $b_1$ the first Betti number.
\begin{teo}[Theorem \ref{B1}]\label{B}
Let $\Vb$ be a smooth projective compactification of $V$ such that $\Vb\setminus V$ is a simple normal crossing divisor. The harmonic functions $u$ on $V$ with $M_u(r)=O(\log r)$ form a real vector space of dimension $1+b_1(V)-b_1(\Vb)$.
\end{teo}
In particular, these functions are all constant if and only if $b_1(V)=b_1(\Vb)$. The classification of the functions of logarithmic growth that are already pluriharmonic is known in an equivalent form: it corresponds to the existence and uniqueness of closed logarithmic forms with prescribed real residues and purely imaginary periods \cite[Proposition 6.5]{Pereira}; see also \cite[Theorem 1.1]{Eliyashev}. The contribution of Theorem \ref{B} is that it covers all harmonic functions with this growth. For harmonic functions that are not pluriharmonic the proof gives a growth condition stronger than the one implied by (i), namely the convergence of the integral $\int^\infty\log r\,(rM_u(r)^2)^{-1}dr$ (Proposition \ref{nonplu}). On the surface $\{xy=z\}\subset\C^3$, isomorphic to $\C^2$, one such function is given by an explicit formula and grows like the square of the logarithm (Example \ref{log2}).

The third result concerns functions bounded from below or from above.
\begin{teo}[Theorem \ref{C0}]\label{D}
Every harmonic function on $V$ bounded from below is constant. If $\dim_\C V\ge2$, the Martin boundary of $V$ is a point.
\end{teo}
If $\dim_\C V\ge2$ and the tangent cones at infinity of $V$, as varifolds, are indecomposable and satisfy the assumptions on the singularities required in \cite[Theorem 1.14]{Guo}, Theorem \ref{D} can be deduced from Guo's estimates for the Green function \cite[Corollary 1.13 and Theorem 1.14]{Guo}: they imply that the limits of the normalized quotients of Green functions are bounded, hence constant by Takegoshi's theorem, and the conclusion follows from the Martin representation of positive harmonic functions. Here the tangent cone at infinity is arbitrary: it may have several irreducible components, or components of multiplicity greater than one. Results of Liouville type with no assumption on the sign of the Ricci curvature have recently been obtained in other settings: for positive harmonic functions on shrinking K\"ahler--Ricci solitons \cite{OuSongWu}, and for harmonic functions with a lower bound on properly immersed minimal discs with quadratic area growth \cite{CM2}. The metrics or the topology in these two classes differ from those considered here.

Theorem \ref{A} and the dimension formula extend to irreducible affine varieties with isolated singularities, or with singular locus of complex codimension at least $3$, for harmonic functions on the regular part that are bounded near the singular points (Theorem \ref{T} and Corollary \ref{dimsing}); in the formula, the Betti numbers are those of a resolution of singularities and of a compactification of it.

The proof of Theorem \ref{A} is based on the Lelong--Jensen formula. The normalized energy of a harmonic function on balls is nondecreasing \cite{Takegoshi}. Its increment contains a term given by the norm of the form $i\partial\bar\partial u$, which is primitive and harmonic, and satisfies in turn a monotonicity formula. Stokes' formula also gives an inequality between the normalized energy of $u$ and that of $i\partial\bar\partial u$ on balls of radii $r$ and $2r$. If this form does not vanish, it follows that the normalized energy of $u$ grows faster than the logarithm, and a weighted Caccioppoli inequality transfers this growth to $u$. If the form vanishes, $u$ is pluriharmonic and we restrict it to algebraic curves, where sublogarithmic growth implies that it is constant. Part (i) uses only the volume growth and the complex structure. For plurisubharmonic functions, on complete K\"ahler manifolds with nonnegative bisectional curvature, a sublogarithmic Liouville theorem is due to Ni and Tam \cite[Theorem 3.2]{NiTam}; in the same paper it is proved that, under the same curvature assumption, harmonic functions of subquadratic growth are pluriharmonic \cite[Lemma 4.3]{NiTam}. This assumption is not satisfied by the varieties considered here, except in the flat case. On complete Calabi--Yau manifolds with maximal volume growth, whose metric is Ricci-flat, the same conclusion holds for harmonic functions of polynomial growth of degree less than $2$ \cite[Theorem 1.2]{Chiu}.

Theorem \ref{D} requires more precise information on the geometry at infinity. The tangent cone at infinity may be reducible, and its components may correspond to parts of $V$ joined by necks whose width is negligible with respect to the distance from the origin. For positive harmonic functions defined only on an annulus, a Harnack inequality with constant independent of the radius then fails in general. Using a Poincar\'e inequality obtained in \cite{M4} for branched coverings of the disc, we prove that the supremum of a positive harmonic function over the annuli of radius $R$ is at most $\exp(C\sqrt{\log R})$ times its mean over the ball of radius $R$. On the other hand, the volume ratio of $V$ converges to its limit at a polynomial rate, by Crofton's formula. The relative increment of the mean, from radius $R$ to radius $2R$, is controlled by the product of these two quantities, which is summable over dyadic scales. The function is therefore bounded, hence constant.

Section \ref{s:prel} collects the preliminaries. Each of Sections \ref{s:A}, \ref{s:B} and \ref{s:C} is devoted to one of the three theorems: it contains the statement, the structure of the proof and, in order, the lemmas and propositions that make it up. Section \ref{s:sing} deals with varieties with singularities.

\section{Preliminaries}\label{s:prel}
\subsection*{Notation}
$V\subset\C^N$ is a smooth irreducible affine algebraic variety, $n=\dim_\C V\ge1$ and $d=2n$. Being smooth and irreducible, $V$ is a connected complex manifold; it is closed in $\C^N$ and noncompact. On $V$ we consider the induced metric, with scalar product $\langle\cdot,\cdot\rangle$, measure $\tau$, gradient $\nabla$ and Laplacian $\Delta=\operatorname{div}\nabla$. We denote by $dS$ the induced measure on regular hypersurfaces, by $\kappa_d$ the volume of the unit ball of $\R^d$, and by $\lambda$ the Lebesgue measure on $\C^j$, for every $j$. We set
\[
V_r=V\cap\{\rho<r\},\qquad L_r=V\cap\{\rho=r\},\qquad A(s,r)=V\cap\{s<\rho<r\},
\]
and $B(x,r)$ is the ball of $\C^N$ with center $x$ and radius $r$. Unless otherwise specified, functions are real valued. We set $\osc_Ef=\sup_Ef-\inf_Ef$. The letters $C,c$ denote positive constants that depend only on $V$ and on the indicated choices, and may change from one formula to the next; in particular they do not depend on the function under consideration nor on the radius. The expression ``for $R$ large'' means for $R\ge R_0$, with $R_0$ depending on the same data.

\subsection*{Minimality}
We set $\dc=\frac i2(\bar\partial-\partial)$, so that $d\dc=i\partial\bar\partial$. The induced metric is K\"ahler, with form $\omega=\frac12d\dc\rho^2$, and $d\tau=\omega^n/n!$. The coordinates of $\C^N$ are harmonic on $V$ and
\begin{equation}\label{quad}
\Delta|x-y|^2=2d\qquad(y\in\C^N),\qquad|\nabla\rho|\le1 .
\end{equation}
It follows that, where $\rho>0$,
\begin{equation}\label{peso}
\Delta\rho^{2-d}=-d(d-2)\rho^{-d}\bigl(1-|\nabla\rho|^2\bigr)\le0 .
\end{equation}
The function $\rho^2$ is real analytic and, by \eqref{quad}, is not constant on any open set; its critical points form a set of measure zero. By the coarea formula, if $f$ is locally integrable on $V$, the function $t\mapsto\int_{V_t}f\,d\tau$ is absolutely continuous on compact intervals of $(0,\infty)$, with derivative $\int_{L_t}f|\nabla\rho|^{-1}dS$ for almost every $t$. The same holds with $|x-y|$ in place of $\rho$.

\begin{lemma}[Mean value]\label{media}
If $x_0\in V$, $r>0$ and $v\ge0$ is continuous and subharmonic on $V\cap B(x_0,r)$, then $v(x_0)\le(\kappa_dr^d)^{-1}\int_{V\cap B(x_0,r)}v\,d\tau$.
\end{lemma}
\begin{proof}
Let $q=|x-x_0|$ and $I(t)=\int_{\{q<t\}}v\,d\tau$. Using as test function a smooth convex approximation of $(t^2-q^2)_+$, from \eqref{quad} we obtain $2d\,I(t)\le2t\int_{\{q=t\}}v|\nabla q|\,dS\le2t\,I'(t)$ for almost every $t<r$. Hence $t^{-d}I(t)$ is nondecreasing, and it tends to $\kappa_dv(x_0)$ as $t\to0$.
\end{proof}

\subsection*{The Lelong--Jensen formula}
Let $\beta=d\dc\rho^2=2\omega$. Where $\rho>0$ we have
\begin{equation}\label{log}
d\dc\log\rho^2=\frac{\beta}{\rho^2}-\frac{d\rho^2\wedge\dc\rho^2}{\rho^4}\ge0 ,
\end{equation}
because $\log\rho^2$ is plurisubharmonic.
\begin{lemma}\label{LJ}
Let $1\le k\le n$ and let $\Psi$ be a smooth real form of type $(n-k,n-k)$ on $V$. For $0<t_1<t_2$
\begin{align*}
\frac1{t_2^{k}}\int_{\{\rho^2<t_2\}}\Psi\wedge\beta^k&-\frac1{t_1^{k}}\int_{\{\rho^2<t_1\}}\Psi\wedge\beta^k
=\int_{\{t_1<\rho^2<t_2\}}\Psi\wedge(d\dc\log\rho^2)^k\\
&+k\int_{t_1}^{t_2} t^{-k-1}\int_{\{\rho^2<t\}}(t-\rho^2)\,d\dc\Psi\wedge\beta^{k-1}\,dt .
\end{align*}
\end{lemma}
\begin{proof}
For every regular value $t$ of $\rho^2$ let
\[
f_1(t)=\int_{\{\rho^2<t\}}\Psi\wedge\beta^k,\qquad f_2(t)=\int_{\{\rho^2=t\}}\Psi\wedge\dc\rho^2\wedge\beta^{k-1}.
\]
We have $d\dc(t-\rho^2)_+=-\mathbf 1_{\{\rho^2<t\}}\beta+\delta(t-\rho^2)\,d\rho^2\wedge\dc\rho^2$ in the sense of currents, with $\delta$ the Dirac mass. The function $(t-\rho^2)_+$ has compact support and $\beta$ is closed, so two integrations by parts give
\[
f_2(t)-f_1(t)=\int_{\{\rho^2<t\}}(t-\rho^2)\,d\dc\Psi\wedge\beta^{k-1}.
\]
By \eqref{log}, since $(d\rho^2\wedge\dc\rho^2)^2=0$, the first integral on the right-hand side of the statement is $\int_{t_1}^{t_2}(t^{-k}f_1'(t)-kt^{-k-1}f_2(t))\,dt$. On the other hand $(t^{-k}f_1)'=t^{-k}f_1'-kt^{-k-1}f_1$. The claim follows by subtraction.
\end{proof}

\subsection*{Volume growth}
For $r>0$ let $\theta(r)=r^{-d}\tau(V_r)$, and let
\[
\omega_{FS}=\frac1{2\pi}d\dc\log|x|^2=\frac i{2\pi}\partial\bar\partial\log|x|^2\qquad\text{on }\C^N\setminus\{0\},
\]
the pull-back of the Fubini--Study form of $\PP^{N-1}$, normalized to have integral $1$ on lines. If $n<N$, let $\mathbb G$ be the Grassmannian of linear subspaces of $\C^N$ of codimension $n$, with the probability measure $\gamma$ invariant under the unitary group. We denote by $\deg V$ the degree of the closure of $V$ in $\PP^N$.
\begin{lemma}\label{crofton}
The function $\theta$ is nondecreasing. If $n<N$ and $0<R<R'$,
\begin{equation}\label{cr}
\theta(R')-\theta(R)=\kappa_d\int_{A(R,R')}\omega_{FS}^n=\kappa_d\int_{\mathbb G}\#\bigl(\Lambda\cap A(R,R')\bigr)\,d\gamma(\Lambda),
\end{equation}
and for almost every $\Lambda\in\mathbb G$ the set $(\Lambda\cap V)\setminus\{0\}$ has at most $\deg V$ elements. Moreover
\begin{equation}\label{vol}
\tau(V\cap B(y,r))\le(\deg V)\,\kappa_dr^d\quad(y\in\C^N,\ r>0),\qquad\tau(V_r)\ge cr^d\quad(r\text{ large}).
\end{equation}
\end{lemma}
\begin{proof}
Lemma \ref{LJ} with $\Psi=1$ and $k=n$, since $\beta^n=2^nn!\,d\tau$ and $\kappa_d=\pi^n/n!$, gives the monotonicity of $\theta$ and the first equality in \eqref{cr}. The lower bound in \eqref{vol} follows from monotonicity. If $n=N$ then $V=\C^N$ and the upper bound is immediate; let $n<N$.

Let $\mathcal I=\{(x,\Lambda):x\in\Lambda\setminus\{0\}\}\subset(\C^N\setminus\{0\})\times\mathbb G$. By Crofton's formula \cite[Ch. III, Corollary 7.11]{Demailly} the form $\omega_{FS}^n$ is the integral along the fibers of $\mathcal I\to\C^N\setminus\{0\}$ of the pull-back of $\gamma$, regarded as a form of top degree on $\mathbb G$. Integrating over $A(R,R')$, the area formula for the projection to $\mathbb G$ of the set $\{(x,\Lambda)\in\mathcal I:x\in A(R,R')\}$, which has the same dimension as $\mathbb G$, gives the second equality. For almost every $\Lambda$ the fibers of this projection consist of isolated points, at which $\Lambda$ and $V$ are transversal; by B\'ezout's theorem there are at most $\deg V$ of them.

Let $y\in\C^N\setminus V$. Applying \eqref{cr} to the translated variety $V-y$, which has the same degree and does not contain $0$, and letting $R$ tend to $0$, we obtain the upper bound in \eqref{vol}. If $y\in V$ we choose a sequence $y_j\to y$ with $y_j\notin V$; since $B(y,r)\subset B(y_j,r+|y-y_j|)$, the estimate passes to the limit.
\end{proof}

\section{The minimal growth of harmonic functions}\label{s:A}
\begin{teorema}\label{A1}
Let $V\subset\C^N$ be a smooth irreducible affine algebraic variety and let $u$ be a harmonic function on $V$.
\begin{enumerate}[label=(\roman*),nosep]
\item If $\liminf_{r\to\infty}M_u(r)/\log r<\infty$, then $u$ is pluriharmonic.
\item If $\liminf_{r\to\infty}M_u(r)/\log r=0$, then $u$ is constant.
\end{enumerate}
\end{teorema}
\subsection{Structure of the proof}
Let $\Omega_u=d\dc u$ and, for $r>0$,
\[
H_u(r)=r^{2-d}\int_{V_r}|\nabla u|^2d\tau,\qquad K_u(r)=r^{4-d}\int_{V_r}|\Omega_u|^2d\tau .
\]
The function $u$ is pluriharmonic if and only if $\Omega_u=0$; for $n=1$ every harmonic function is, and Steps 1 to 6 concern the case $n\ge2$. The proof consists of the following steps.
\begin{enumerate}[label=Step~\arabic*.,leftmargin=*]
\item \emph{Forms associated with $u$.} Lemma \ref{HR} expresses $|\nabla u|^2$ and $|\Omega_u|^2$ in terms of the form $du\wedge\dc u$ and of its $d\dc$. The harmonicity of $u$ is used here.
\item \emph{Monotonicity of $H_u$.} From Lemma \ref{HR} and the Lelong--Jensen formula (Lemma \ref{LJ}), Proposition \ref{monH} deduces that $H_u$ is nondecreasing and bounds its increment from below in terms of $K_u$.
\item \emph{Monotonicity of $K_u$.} Proposition \ref{monO} computes the derivative of $K_u$, which is nonnegative and controls the contraction of $\Omega_u$ with $\nabla\rho$.
\item \emph{Relation between $H_u$ and $K_u$.} From Proposition \ref{monO} and Stokes' formula, Lemma \ref{diff} deduces the inequality $K_u(r)^2\le C\,H_u(2r)\,(K_u(2r)-K_u(r))$.
\item \emph{Weighted energy.} Lemma \ref{en} bounds $\int_{V_r}\min\{1,\rho^{2-d}\}|\nabla u|^2d\tau$ from above by $M_u(2r)^2$, up to a constant.
\item \emph{Functions that are not pluriharmonic.} If $\Omega_u\not\equiv0$, Propositions \ref{monH} and \ref{monO} and Lemma \ref{diff} imply the convergence of the series $\sum_jH_u(2^j)^{-1}$, extended to $j$ large. With Lemma \ref{en} we obtain Proposition \ref{nonplu}, and in particular $M_u(r)/\log r\to\infty$.
\item \emph{Pluriharmonic functions.} Proposition \ref{plu} deals with the functions with $\Omega_u=0$, by restriction to algebraic curves.
\item \emph{Conclusion.} Part (i) follows from Proposition \ref{nonplu}; part (ii) from part (i) and Proposition \ref{plu}.
\end{enumerate}

\subsection{Steps 1--3: two monotonicity formulas}
In this subsection $n\ge2$ and $u$ is a harmonic function on $V$. The norm of a $2$-form $\Omega$ is $|\Omega|^2=\frac12\sum_{i,j}\Omega(e_i,e_j)^2$, with $(e_i)$ an orthonormal basis of the tangent space.
\begin{lemma}\label{HR}
The form $\alpha_u=du\wedge\dc u$ is semipositive of type $(1,1)$. There are constants $c_n,c_n'>0$, depending only on $n$, such that
\[
\alpha_u\wedge\beta^{n-1}=c_n|\nabla u|^2\,d\tau,\qquad d\dc\alpha_u\wedge\beta^{n-2}=c_n'|\Omega_u|^2\,d\tau .
\]
\end{lemma}
\begin{proof}
We have $\alpha_u=i\,\partial u\wedge\bar\partial u$, whence semipositivity and the first formula. Moreover $d\dc\alpha_u=-(i\partial\bar\partial u)^2=-\Omega_u^2$. At a point we choose an orthonormal basis $e_1,Je_1,\dots,e_n,Je_n$ of the tangent space, with $J$ the complex structure and dual basis $e^j$ and $(Je_j)^*$, in which
\[
\Omega_u=\sum_j\mu_j\,e^j\wedge(Je_j)^*,\qquad\omega=\sum_je^j\wedge(Je_j)^* .
\]
Since $\Delta u=0$, $\sum_j\mu_j=0$ and hence $-2\sum_{i<j}\mu_i\mu_j=\sum_j\mu_j^2=|\Omega_u|^2$. It follows that $-\Omega_u^2\wedge\omega^{n-2}=(n-2)!\,|\Omega_u|^2d\tau$.
\end{proof}

\begin{prop}\label{monH}
$H_u$ is nondecreasing and, for $0<r_1<r_2$,
\[
H_u(r_2)-H_u(r_1)\ge c\int_{r_1}^{r_2}t^{1-d}\int_{V_t}(t^2-\rho^2)|\Omega_u|^2\,d\tau\,dt\ge c\int_{r_1}^{r_2}K_u(t/2)\,\frac{dt}t .
\]
\end{prop}
\begin{proof}
We apply Lemma \ref{LJ} with $\Psi=\alpha_u$, $k=n-1$, $t_1=r_1^2$, $t_2=r_2^2$. By Lemma \ref{HR} the left-hand side is $c_n(H_u(r_2)-H_u(r_1))$. The first term on the right is nonnegative, since $\alpha_u$ and $d\dc\log\rho^2$ are semipositive; the second is rewritten using Lemma \ref{HR} and replacing $t$ with $t^2$. For the last inequality we restrict the inner integral to $V_{t/2}$, where $t^2-\rho^2\ge\frac34t^2$.
\end{proof}
The monotonicity of $H_u$ is a special case of \cite[Theorem 1]{Takegoshi}.

\begin{prop}\label{monO}
The function $K_u$ is locally absolutely continuous on $(0,\infty)$ and nondecreasing. For almost every $r$
\begin{equation}\label{Kprimo}
K_u'(r)=r^{4-d}\int_{L_r}\Bigl(|\Omega_u|^2\,\frac{1-|\nabla\rho|^2}{|\nabla\rho|}+\frac{2|\iota_{\nabla\rho}\Omega_u|^2}{|\nabla\rho|}\Bigr)dS ,
\end{equation}
where $\iota_X\Omega=\Omega(X,\cdot)$.
\end{prop}
\begin{proof}
We write $\Omega=\Omega_u$. The form $\Omega$ is closed and of type $(1,1)$, and it is primitive because $u$ is harmonic. Hence $*\Omega=-\Omega\wedge\omega^{n-2}/(n-2)!$ is closed, and $\Omega$ is also coclosed. Let $\Sigma$ be the symmetric tensor
\[
\Sigma(X,Y)=\tfrac12|\Omega|^2\langle X,Y\rangle-\langle\iota_X\Omega,\iota_Y\Omega\rangle .
\]
Since $\Omega$ is closed and coclosed, $\Sigma$ is divergence free. Moreover $\tr\Sigma=(\frac d2-2)|\Omega|^2$, because $\sum_i|\iota_{e_i}\Omega|^2=2|\Omega|^2$. From $\Omega(JX,JY)=\Omega(X,Y)$ it follows that $\Sigma(JX,JY)=\Sigma(X,Y)$.

Let $X_0=\nabla(\rho^2/2)=\rho\nabla\rho$. If $\mathrm{II}$ is the second fundamental form of $V$ in $\C^N$,
\[
\Hess(\rho^2/2)(X,Y)=\langle X,Y\rangle+\langle x,\mathrm{II}(X,Y)\rangle ,
\]
and $\mathrm{II}(JX,JY)=-\mathrm{II}(X,Y)$, because $V$ is a complex submanifold. The contraction of $\Sigma$ with the term containing $\mathrm{II}$ therefore vanishes, and the divergence of the field dual to $\Sigma(X_0,\cdot)$ is $(\frac d2-2)|\Omega|^2$. Integrating over $V_r$, for almost every $r$,
\[
(d-4)\int_{V_r}|\Omega|^2d\tau=r\int_{L_r}\Bigl(|\Omega|^2|\nabla\rho|-\frac{2|\iota_{\nabla\rho}\Omega|^2}{|\nabla\rho|}\Bigr)dS .
\]
By the coarea formula the function $r\mapsto\int_{V_r}|\Omega|^2d\tau$ is locally absolutely continuous, and for almost every $r$ its derivative is $\int_{L_r}|\Omega|^2|\nabla\rho|^{-1}dS$. Differentiating the product $r^{4-d}\int_{V_r}|\Omega|^2d\tau$ and substituting the previous identity we obtain \eqref{Kprimo}, whose right-hand side is nonnegative.
\end{proof}
Proposition \ref{monO} belongs to the monotonicity formulas for $J$-invariant forms satisfying a conservation law, studied in \cite{DongLin}.

\subsection{Step 4: an inequality between $H_u$ and $K_u$}
\begin{lemma}\label{diff}
Let $n\ge2$ and let $u$ be harmonic on $V$. For every $r>0$
\[
K_u(r)^2\le C\,H_u(2r)\,\bigl(K_u(2r)-K_u(r)\bigr),
\]
with $C$ depending only on $d$.
\end{lemma}
\begin{proof}
We write $\Omega=\Omega_u$. From \eqref{Kprimo} and the coarea formula
\begin{equation}\label{inc}
K_u(2r)-K_u(r)\ge2\int_{A(r,2r)}\rho^{4-d}|\iota_{\nabla\rho}\Omega|^2\,d\tau .
\end{equation}
Let $\chi=\varsigma(\rho)$, with $\varsigma$ equal to $1$ on $[0,r]$, to $0$ on $[2r,\infty)$ and linear on $[r,2r]$; hence $d\chi=-r^{-1}d\rho$ on $A(r,2r)$. Since $\Omega=d\dc u$ and $\omega$ are closed, Stokes' formula, applied after approximating $\chi$ by smooth functions, gives
\[
-\int_V\chi\,\Omega^2\wedge\omega^{n-2}=\int_Vd\chi\wedge\dc u\wedge\Omega\wedge\omega^{n-2}.
\]
By the proof of Lemma \ref{HR} the left-hand side is $(n-2)!\int\chi|\Omega|^2d\tau$. Since $*\Omega=-\Omega\wedge\omega^{n-2}/(n-2)!$, the right-hand side is $-(n-2)!\int\langle d\chi\wedge\dc u,\Omega\rangle d\tau$. The scalar product $\langle d\chi\wedge\dc u,\Omega\rangle$ is the value of $\Omega$ on the vectors dual to $d\chi$ and $\dc u$, and $|\dc u|=\frac12|\nabla u|$. Hence
\[
\int_{V_r}|\Omega|^2\,d\tau\le\frac1{2r}\int_{A(r,2r)}|\iota_{\nabla\rho}\Omega|\,|\nabla u|\,d\tau
\le\frac1{2r}\Bigl(\int_{A(r,2r)}|\iota_{\nabla\rho}\Omega|^2d\tau\Bigr)^{1/2}\Bigl(\int_{V_{2r}}|\nabla u|^2d\tau\Bigr)^{1/2}.
\]
By \eqref{inc} the first integral in the last expression is at most $Cr^{d-4}(K_u(2r)-K_u(r))$, and the second is $(2r)^{d-2}H_u(2r)$. Multiplying by $r^{4-d}$, the powers of $r$ cancel.
\end{proof}

\subsection{Steps 5--6: functions that are not pluriharmonic}
\begin{lemma}[Weighted energy]\label{en}
Let $n\ge2$ and $w=\min\{1,\rho^{2-d}\}$. For every harmonic function $u$ on $V$ and every $r\ge1$
\[
\int_{V_r}w|\nabla u|^2\,d\tau\le C\,M_u(2r)^2 .
\]
\end{lemma}
\begin{proof}
By \eqref{peso} the Lipschitz function $w$ is weakly superharmonic, being locally constant or the minimum of two superharmonic functions. Let $\chi$ be a Lipschitz function of $\rho$, equal to $1$ for $\rho\le r$ and to $0$ for $\rho\ge2r$, with $0\le\chi\le1$ and $|\nabla\chi|\le1/r$. From $\Delta u^2=2|\nabla u|^2$
\begin{align*}
\int w\chi^2|\nabla u|^2
&=-\frac12\int\langle\nabla w,\nabla(\chi^2u^2)\rangle+\int u^2\chi\langle\nabla w,\nabla\chi\rangle-2\int w\chi u\langle\nabla\chi,\nabla u\rangle\\
&\le\int u^2\chi|\nabla w||\nabla\chi|+\frac12\int w\chi^2|\nabla u|^2+2\int wu^2|\nabla\chi|^2 ,
\end{align*}
with integrals with respect to $\tau$. On $\{r<\rho<2r\}$ we have $|\nabla w||\nabla\chi|+w|\nabla\chi|^2\le Cr^{-d}$, and we conclude by \eqref{vol}.
\end{proof}

\begin{prop}\label{nonplu}
Let $u$ be a harmonic function on $V$ that is not pluriharmonic. Then
\begin{equation}\label{integ}
\int_{r_0}^\infty\frac{\log r}{r\,M_u(r)^2}\,dr<\infty
\end{equation}
for every $r_0>1$ with $M_u(r_0)>0$, and $M_u(r)/\log r\to\infty$ as $r\to\infty$.
\end{prop}
\begin{proof}
If $n=1$ every harmonic function is pluriharmonic; hence $n\ge2$. The constants $C,c$ do not depend on the indices $j$. For $j\in\mathbb N$ let $h_j=H_u(2^j)$ and $k_j=K_u(2^j)$. The two sequences are nondecreasing and, since $\Omega_u\not\equiv0$, there is $j_0$ with $k_j\ge k_{j_0}>0$ for $j\ge j_0$. Let $j\ge j_0$. From Lemma \ref{diff} it follows that $h_{j+1}>0$, $k_{j+1}>k_j$ and
\begin{equation}\label{reciproco}
\frac1{h_{j+1}}\le C\,\frac{k_{j+1}-k_j}{k_j^2}.
\end{equation}

\emph{The series $\sum_{j>j_0}1/h_j$ converges.} All the sums below are extended to indices $j\ge j_0$. Let $\mathcal J$ be the set of indices $j\ge j_0$ with $k_{j+1}\le2k_j$. If $j\in\mathcal J$, the right-hand side of \eqref{reciproco} is at most $2C(k_j^{-1}-k_{j+1}^{-1})$; hence $\sum_{j\in\mathcal J}h_{j+1}^{-1}\le2C/k_{j_0}$. If $j\ge j_0$ does not belong to $\mathcal J$, Proposition \ref{monH} between $2^{j+1}$ and $2^{j+2}$ gives $h_{j+2}\ge c\,k_j$. Along these indices $k_j$ grows at least like a geometric progression of ratio $2$, hence $\sum_{j\notin\mathcal J}h_{j+2}^{-1}<\infty$. Since $h_{j+2}\ge h_{j+1}$, we also have $\sum_{j\in\mathcal J}h_{j+2}^{-1}\le\sum_{j\in\mathcal J}h_{j+1}^{-1}<\infty$, and the series $\sum_jh_{j+2}^{-1}$ converges.

\emph{From the series to the integral.} If $e_u(t)=\int_{V_t}|\nabla u|^2d\tau=t^{d-2}H_u(t)$, by the coarea formula, for $r>1$,
\[
\int_{A(1,r)}\rho^{2-d}|\nabla u|^2d\tau=\int_1^rt^{2-d}e_u'(t)\,dt=H_u(r)-H_u(1)+(d-2)\int_1^rH_u(t)\frac{dt}t .
\]
By the monotonicity of $H_u$ and Lemma \ref{en}, with $r=2^{2j}$ and $j\ge1$,
\[
(d-2)\,j\log2\;h_j\le(d-2)\int_{2^j}^{2^{2j}}H_u(t)\frac{dt}t\le C\,M_u(2^{2j+1})^2 .
\]
Hence $\sum_jj\,M_u(2^{2j+1})^{-2}<\infty$, where the sum is extended to $j>j_0$. Since $M_u$ is nondecreasing, the integral in \eqref{integ} over $[2^{2j+1},2^{2j+3}]$ is at most $C\,j\,M_u(2^{2j+1})^{-2}$, and \eqref{integ} follows.

\emph{Growth.} For $r$ large
\[
\int_{\sqrt r}^r\frac{\log t}{t\,M_u(t)^2}\,dt\ge\frac1{M_u(r)^2}\int_{\sqrt r}^r\frac{\log t}t\,dt=\frac38\,\frac{(\log r)^2}{M_u(r)^2} .
\]
The left-hand side tends to zero by \eqref{integ}, hence $M_u(r)/\log r\to\infty$.
\end{proof}

\subsection{Step 7: pluriharmonic functions}
\begin{prop}\label{plu}
If $u$ is pluriharmonic on $V$ and $\liminf_{r\to\infty}M_u(r)/\log r=0$, then $u$ is constant.
\end{prop}
\begin{proof}
Let $x_0\in V$ and let $\mathsf L$ be a complex line in $T_{x_0}V$. We choose $n-1$ polynomials of degree $1$ vanishing at $x_0$ whose differentials, restricted to $T_{x_0}V$, are linearly independent and have common kernel $\mathsf L$; if $n=1$ no choice is needed. The set of their common zeros in $V$ is, near $x_0$, a smooth complex curve tangent to $\mathsf L$. Let $\Gamma$ be its irreducible algebraic component containing this germ. $\Gamma$ is an affine curve; let $\varphi:S\setminus P\to\Gamma$ be its normalization, where $S$, a compact connected Riemann surface, is the normalization of the projective closure of $\Gamma$ and $P\subset S$ is the finite nonempty set of points at infinity. The function $h=u\circ\varphi$ is harmonic on $S\setminus P$, because $d\dc h=\varphi^*d\dc u=0$.

Let $\zeta$ be a local coordinate centered at a point of $P$, defined for $|\zeta|<\epsilon$. The components of $\varphi$ are meromorphic in $\zeta$ and, since $\varphi$ is proper, at least one of them has a pole. Hence there is an integer $m\ge1$ with
\[
c|\zeta|^{-m}\le\rho(\varphi(\zeta))\le C|\zeta|^{-m} .
\]
Let $r_j\to\infty$ with $M_u(r_j)=o(\log r_j)$. Setting $\epsilon_j=(2C/r_j)^{1/m}$, on the circle $|\zeta|=\epsilon_j$ we have $\rho\circ\varphi<r_j$, hence $|h|\le M_u(r_j)=o(\log(1/\epsilon_j))$ as $j\to\infty$. For $0<|\zeta|<\epsilon$ the mean of $h$ on the circle of radius $|\zeta|$ is $\hat a_0+\hat b_0\log|\zeta|$, and its Fourier coefficient of index $k\ne0$ is $\hat a_k|\zeta|^{|k|}+\hat b_k|\zeta|^{-|k|}$, with $\hat a_k,\hat b_k\in\C$ constant. For $|\zeta|=\epsilon_j$ these quantities are $o(\log(1/\epsilon_j))$; hence $\hat b_k=0$ for every $k$. Near the point under consideration $h$ therefore coincides with the solution of the Dirichlet problem in a disc. The function $h$ extends harmonically to the points of $P$, and is constant on $S$. It follows that $du_{x_0}$ vanishes on $\mathsf L$. Since $x_0$ and $\mathsf L$ are arbitrary and $V$ is connected, $u$ is constant.
\end{proof}
\subsection{Step 8: conclusion}
\begin{proof}[Proof of Theorem \ref{A1}]
If $u$ is not pluriharmonic, Proposition \ref{nonplu} gives $M_u(r)/\log r\to\infty$. This proves (i). Under the assumption of (ii), $u$ is therefore pluriharmonic, and by Proposition \ref{plu} it is constant.
\end{proof}

\begin{oss}[Intermediate growth]
Condition \eqref{integ} is stronger than $M_u(r)/\log r\to\infty$: for instance, no harmonic function that is not pluriharmonic satisfies $M_u(r)=O\bigl(\log r\,(\log\log r)^{1/2}\bigr)$. The function of Example \ref{log2} satisfies $M_u(r)=2(\log r)^2+O(1)$, $K_u(r)=4\pi^2(\log(1+r^2))^2$ and $H_u(r)\sim32\pi^2(\log r)^3$; for it the two sides of the inequality of Lemma \ref{diff} have the same order of magnitude.
\end{oss}
\begin{oss}[Assumptions]
The proof of part (i) uses only the volume estimate \eqref{vol}, and that of part (ii) also Proposition \ref{plu}. For a closed complex submanifold of $\C^N$ Euclidean volume growth is equivalent to algebraicity, by a theorem of Stoll recalled in \cite[Remark 2]{Takegoshi}. Without this assumption part (ii) fails, even if the volume grows only slightly faster. For $k\ge2$ the image of the curve $z\mapsto(z,e^{z^k},e^{-z^k},e^{iz^k},e^{-iz^k})$ in $\C^5$ has area of order $r^2\log r$ in the ball of radius $r$, and the harmonic function $\mathrm{Re}\,z$ is $O((\log r)^{1/k})$, because on this curve $|z|^k\le C\log\rho$ for $\rho$ large. Irreducibility serves only to guarantee connectedness: if $V$ is smooth with $j$ irreducible components, these are disjoint and Theorem \ref{A1} applies to each of them. In part (ii) the complex structure is necessary. Let $d\ge3$ and let $\mathcal K\subset\R^{d+1}$ be the catenoid, a minimal hypersurface of revolution with Euclidean volume growth. If $t\in\R$ is the signed arc length along the profile, with $t=0$ at the point closest to the axis, and $\mathsf r(t)$ is the distance from the axis, the metric is $dt^2+\mathsf r(t)^2g_{S^{d-1}}$, with $g_{S^{d-1}}$ the metric of the unit sphere, and $\mathsf r(t)\ge c(1+|t|)$. The function
\[
t\longmapsto\int_0^t\mathsf r(t')^{1-d}\,dt'
\]
is harmonic on $\mathcal K$, is nonconstant and is bounded, because $d\ge3$.
\end{oss}

\section{Harmonic functions of logarithmic growth}\label{s:B}
Let $\Vb$ be a smooth projective variety containing $V$ as a Zariski open subset, such that $E=\Vb\setminus V=E_1\cup\dots\cup E_k$ is a simple normal crossing divisor, with irreducible components $E_i$. Such a compactification exists by Hironaka's theorem \cite{Hironaka}. For every $i$ let $s_i$ be a holomorphic section of the line bundle $\mathcal O(E_i)$ with divisor $E_i$, and fix a smooth Hermitian metric $|\cdot|_i$ on this bundle.

\begin{teorema}\label{B1}
The harmonic functions $u$ on $V$ with $M_u(r)=O(\log r)$ are pluriharmonic and form a real vector space of dimension $1+b_1(V)-b_1(\Vb)$.
\end{teorema}
For the functions that are already pluriharmonic the result can be deduced, by means of Lemma \ref{Loj}, from \cite[Proposition 6.5]{Pereira}: the form $2\partial u$ is logarithmic along $E$, closed, with real residues and purely imaginary periods. The number $b_1(V)-b_1(\Vb)$ is the dimension of the graded piece of weight $2$ of the mixed Hodge structure on $H^1(V)$ \cite[Section 3.2]{Deligne}. We give here a direct proof. Since the space under consideration does not depend on the compactification, neither does its dimension.
\subsection{Structure of the proof}
Let $\mathcal P$ be the space of harmonic functions $u$ on $V$ with $M_u(r)=O(\log r)$. By Theorem \ref{A1}(i) the elements of $\mathcal P$ are pluriharmonic. We denote by $[E_i]$ both the current of integration on $E_i$ and its class in $H^2(\Vb,\R)$, and we set
\[
\mathsf c:\R^k\longrightarrow H^2(\Vb,\R),\qquad\mathsf c(a_1,\dots,a_k)=\sum_{i=1}^ka_i[E_i].
\]
The proof consists of the following steps.
\begin{enumerate}[label=Step~\arabic*.,leftmargin=*]
\item \emph{Comparison between $\rho$ and the divisor at infinity.} Lemma \ref{Loj} shows that $\log\rho$ is comparable, up to multiplicative and additive constants, to $\sum_i\log(1/|s_i|_i)$. The growth $O(\log r)$ thus becomes a local condition near $E$.
\item \emph{Coefficients at infinity.} From Lemma \ref{Loj}, Lemma \ref{coeff} deduces that every $u\in\mathcal P$ has, along each $E_i$, a logarithmic singularity with constant coefficient $a_i(u)$. We obtain a linear map $u\mapsto(a_i(u))$ from $\mathcal P$ to $\R^k$.
\item \emph{Kernel and image.} By Proposition \ref{iso} the kernel of this map consists of the constants, and its image is $\ker\mathsf c$. The inclusion $\ker\mathsf c\subset\{(a_i(u))\}$ uses the $\partial\bar\partial$-lemma and again Lemma \ref{Loj}.
\item \emph{Computation of the dimension.} Lemma \ref{gysin} gives $\dim\ker\mathsf c=b_1(V)-b_1(\Vb)$.
\item \emph{Conclusion.} Theorem \ref{B1} follows from Proposition \ref{iso} and Lemma \ref{gysin}.
\end{enumerate}

\subsection{Steps 1--2: behavior near the divisor at infinity}
\begin{lemma}\label{Loj}
There is $C>0$ such that, on $V\cap\{\rho\ge2\}$,
\[
C^{-1}\log\rho-C\le\sum_{i=1}^k\log\frac1{|s_i|_i}\le C\log\rho+C .
\]
\end{lemma}
\begin{proof}
The function $(1+\rho^2)^{-1}$, extended by the value $0$ on $E$, is continuous on $\Vb$, because $V$ is closed in $\C^N$. The metrics $|\cdot|_i$ can be replaced by continuous semialgebraic metrics, obtained by summing the norms relative to finitely many algebraic trivializations with the weights of a continuous semialgebraic partition of unity; by compactness the ratios are bounded, and the statement does not change. The functions $(1+\rho^2)^{-1}$ and $\prod_i|s_i|_i$ are then continuous and semialgebraic on the compact set $\Vb$, with the same zero set $E$. By the \L ojasiewicz inequality (\cite[Section 2.6]{BCR}, \cite[Theorem 2.12]{Coste}) each of them is bounded from above by a constant times a positive power of the other.
\end{proof}
\begin{lemma}\label{coeff}
Let $u\in\mathcal P$. For every $i$ there is a unique $a_i(u)\in\R$ with the following property: near every point of $E_i$ not belonging to the other components, if $t$ is a local equation of $E_i$, the function $u-a_i(u)\log|t|$ extends to a pluriharmonic function.
\end{lemma}
\begin{proof}
Near a point of $E_i$ not belonging to the other components we choose coordinates $(t,z')$, with $|t|<1$, $z'$ in a polydisc and $E_i=\{t=0\}$. By Lemma \ref{Loj} $|u|\le C_u(1+\log(1/|t|))$ in a smaller neighborhood. The closed form $\dc u$ has constant period on the circles around $\{t=0\}$; if $a_i$ is this period divided by $\pi$, all periods of the holomorphic form $2\partial(u-a_i\log|t|)$ vanish. The number $a_i$ is therefore the only one such that $u-a_i\log|t|$ is the real part of a function $\Upsilon$ holomorphic for $t\ne0$. Let $\Upsilon=\sum_{m\in\mathbb Z}\upsilon_m(z')t^m$ be the Laurent expansion, with $\upsilon_m$ holomorphic. For $m\ge1$ the Fourier coefficient of index $m$ of $\mathrm{Re}\,\Upsilon$ on the circle $|t|=s$ is $\frac12\bigl(\upsilon_m(z')s^m+\overline{\upsilon_{-m}(z')}s^{-m}\bigr)$, and its modulus is $O(1+|\log s|)$. Multiplying by $s^m$ and letting $s$ tend to $0$ we obtain $\upsilon_{-m}=0$. Hence $\Upsilon$ extends to $t=0$. The number $a_i(u)=a_i$ depends neither on the equation $t$, which is determined up to a nowhere vanishing holomorphic factor, nor on the chosen point, because $E_i$ minus the other components is connected.
\end{proof}

\subsection{Step 3: kernel and image}
\begin{prop}\label{iso}
The linear map $\mathcal P\to\R^k$, $u\mapsto(a_1(u),\dots,a_k(u))$, has the constant functions as kernel and $\ker\mathsf c$ as image. Every $u\in\mathcal P$ is locally integrable on $\Vb$ and satisfies, in the sense of currents,
\begin{equation}\label{corr}
d\dc u=\pi\sum_{i=1}^ka_i(u)[E_i].
\end{equation}
\end{prop}
\begin{proof}
\emph{The image is contained in $\ker\mathsf c$.} Let $u\in\mathcal P$ and $a_i=a_i(u)$. Near an arbitrary point of $E$, let $t_i$ be local equations of the components containing it. By Lemma \ref{coeff} the function $v=u-\sum a_i\log|t_i|$ is pluriharmonic in a polydisc, outside an analytic subset of codimension at least $2$. The closed holomorphic form $\partial v$ extends to the polydisc by Hartogs' theorem, and is the differential of a holomorphic function; twice the real part of the latter differs from $v$ by a constant, because the intersection of the polydisc with $V$ is connected. Hence $v$ extends to a pluriharmonic function, and $u$ is locally integrable. Since $d\dc\log|t_i|=\pi[E_i]$ as a current, \eqref{corr} holds. The current $\sum a_i[E_i]$ is therefore exact, and its class in $H^2(\Vb,\R)$ vanishes.

\emph{Kernel.} If all the $a_i$ vanish, $u$ is pluriharmonic on $\Vb$, hence constant.

\emph{Every element of $\ker\mathsf c$ belongs to the image.} Let $(a_i)\in\ker\mathsf c$. By the Poincar\'e--Lelong formula the function $\psi=\sum a_i\log|s_i|_i$ satisfies $d\dc\psi=\pi\sum a_i[E_i]-\Theta$, with $\Theta$ a smooth closed form of type $(1,1)$ that represents $\pi\sum a_i[E_i]$ in cohomology, and is therefore exact. By the $\partial\bar\partial$-lemma there is a smooth function $\psi_1$ on $\Vb$ with $d\dc\psi_1=\Theta$. The function $u=\psi+\psi_1$ is pluriharmonic on $V$ and satisfies \eqref{corr}. The functions $|s_i|_i$ are bounded from above, hence $\sum_i\bigl|\log|s_i|_i\bigr|\le\sum_i\log(1/|s_i|_i)+C$; since $\psi_1$ is bounded, Lemma \ref{Loj} gives $u\in\mathcal P$.
\end{proof}

\subsection{Steps 4--5: dimension and conclusion}
\begin{lemma}\label{gysin}
We have $\dim\ker\mathsf c=b_1(V)-b_1(\Vb)$.
\end{lemma}
\begin{proof}
By duality $H^j(\Vb,V;\R)\cong H_{2n-j}(E;\R)$; this group is zero for $j=1$ and is $\R^k$, generated by the components, for $j=2$. The exact sequence of the pair is
\[
0\longrightarrow H^1(\Vb,\R)\longrightarrow H^1(V,\R)\longrightarrow\R^k\longrightarrow H^2(\Vb,\R),
\]
and the last map is $\mathsf c$. Its kernel therefore has dimension $b_1(V)-b_1(\Vb)$.
\end{proof}
\begin{proof}[Proof of Theorem \ref{B1}]
By Proposition \ref{iso} $\dim\mathcal P=1+\dim\ker\mathsf c$, and we conclude by Lemma \ref{gysin}.
\end{proof}

\subsection{Remarks and examples}
If $f_1,\dots,f_j$ are nowhere vanishing regular functions on $V$, the functions $\log|f_i|$ belong to $\mathcal P$. In general these functions and the constants do not generate $\mathcal P$: a relation $\sum a_i[E_i]=0$ in cohomology does not imply linear equivalence of the corresponding divisors. For instance, let $V=S\setminus\{p_1,p_2\}$, with $S$ an elliptic curve and $p_1-p_2$ not a torsion point. The nowhere vanishing regular functions on $V$ are constant by Abel's theorem, whereas $\dim\mathcal P=2$.

\begin{cor}\label{C1}
The harmonic functions on $V$ with $M_u(r)=O(\log r)$ are all constant if and only if $b_1(V)=b_1(\Vb)$. In particular this is the case if $b_1(V)=0$.
\end{cor}
\begin{proof}
The first statement is Theorem \ref{B1}. If $b_1(V)=0$ then also $b_1(\Vb)=0$, by the exact sequence in the proof of Lemma \ref{gysin}.
\end{proof}
\begin{es}
(a) For $V=\{x_1\cdots x_N=1\}\subset\C^N$, $N\ge2$, isomorphic to $(\C\setminus\{0\})^{N-1}$, we have $b_1(V)=N-1$ and $b_1(\Vb)=0$. The space of Theorem \ref{B1} has dimension $N$ and is generated by the constants and by $\log|x_1|,\dots,\log|x_{N-1}|$.

(b) If $V$ is a curve, $V=S\setminus P$ with $S$ a compact Riemann surface and $P$ a set of $j$ points, the dimension is $j$.
\end{es}
\begin{es}[A harmonic function with growth $(\log r)^2$]\label{log2}
Let $V=\{(x,y,z)\in\C^3:\ z=xy\}$, isomorphic to $\C^2$ through $(x,y)$. Let
\[
\Lambda(s)=\int_0^s\frac{\log(1+t)}t\,dt\quad(s\ge0),\qquad u=\Lambda(|x|^2)-\Lambda(|y|^2).
\]
The function $\Lambda$ extends real analytically near $s=0$, so $u$ is smooth. The Hermitian matrix of the induced metric in the coordinates $(x,y)$ is
\[
\begin{pmatrix}1+|y|^2&y\bar x\\ x\bar y&1+|x|^2\end{pmatrix}.
\]
Its determinant is $\mathsf q=1+|x|^2+|y|^2$, and the diagonal entries of the inverse are $(1+|x|^2)/\mathsf q$ and $(1+|y|^2)/\mathsf q$. Moreover $u_{x\bar y}=0$ and, from $(s\Lambda'(s))'=1/(1+s)$,
\[
u_{x\bar x}=\frac1{1+|x|^2},\qquad u_{y\bar y}=-\frac1{1+|y|^2} .
\]
Hence $\Delta u=4\mathsf q^{-1}(1-1)=0$. The function $u$ is harmonic and is not pluriharmonic. Since $\Lambda(s)=\frac12(\log s)^2+O(1)$ as $s\to\infty$ and $|x|,|y|\le\rho$, we have $M_u(r)=2(\log r)^2+O(1)$. In accordance with Corollary \ref{C1}, there are no nonconstant harmonic functions of growth $O(\log r)$ on $V$.
\end{es}

\section{Positive harmonic functions}\label{s:C}
\begin{teorema}\label{C0}
Let $V\subset\C^N$ be a smooth irreducible affine algebraic variety.
\begin{enumerate}[label=(\roman*),nosep]
\item Every harmonic function on $V$ bounded from below is constant.
\item If $\dim_\C V\ge2$, the Martin boundary of $V$ is a point.
\end{enumerate}
\end{teorema}
\subsection{Structure of the proof}
Adding a constant, we reduce to a harmonic function $u>0$. The cases $n=1$ and $n=N$ are treated directly in Subsection \ref{s:D}. For $2\le n<N$ we prove that $u$ is bounded, by considering the mean $J_u(r)=r^{-d}\int_{V_r}u\,d\tau$, normalized by $r^d$ instead of the volume of $V_r$. The proof consists of the following steps.
\begin{enumerate}[label=Step~\arabic*.,leftmargin=*]
\item \emph{Increment of the mean.} By Lemma \ref{medie} $J_u$ is nondecreasing, and its increment between $R$ and $2R$ is at most $(\theta(2R)-\theta(R))\sup_{A(R,2R)}u$.
\item \emph{Convergence of the volume.} From Crofton's formula (Lemma \ref{crofton}), Proposition \ref{rate} deduces $\theta(2R)-\theta(R)\le CR^{-\varepsilon_0}$, with $\varepsilon_0>0$.
\item \emph{Poincar\'e inequality on annuli.} Lemma \ref{proj} provides finite linear projections of $V$ onto $\C^n$, Lemma \ref{conn} the connectedness of their slices of complex dimension $1$, Lemma \ref{comune} a set on which the measures associated with several projections are comparable. With inequality \eqref{fibra} for branched coverings of the disc we obtain Proposition \ref{P}: up to an additive error, and with the energy computed on a wider annulus, the Poincar\'e constant of the annulus of radius $R$ is of order $R^2\log R$.
\item \emph{Distribution of $\log u$.} Lemma \ref{coda} applies Proposition \ref{P} to $\log u$ and estimates the measure of the sets where $\log u$ is far from its median $m_R$ on the annulus $A(R/4,4R)$.
\item \emph{Upper bound.} Lemma \ref{coda} and Moser's iteration (Lemma \ref{moser}) give Proposition \ref{Harn}: $\log u\le m_R+C\sqrt{\log R}$ on the annulus $A(R/2,2R)$. Lemma \ref{shift} compares the medians $m_R$ and $m_{2R}$ with each other, and with $\log J_u$.
\item \emph{Conclusion of {\rm(i)}.} Steps 1, 2 and 5 give
\[
J_u(2R)\le\bigl(1+CR^{-\varepsilon_0}e^{C\sqrt{\log R}}\bigr)J_u(R),
\]
whence the boundedness of $J_u$. Lemma \ref{media} implies that $u$ is bounded, and Theorem \ref{A1} that it is constant.
\item \emph{Conclusion of {\rm(ii)}.} For $n\ge2$ $V$ is nonparabolic, and part (i) is applied to the limits of quotients of Green functions.
\end{enumerate}

\subsection{Steps 1--2: mean of a positive function and convergence of the volume}\label{s:vol}
From here to the end of Subsection \ref{s:H} we assume $2\le n<N$. For $r>0$ and for a harmonic function $u\ge0$ on $V$ let
\[
J_u(r)=r^{-d}\int_{V_r}u\,d\tau .
\]
The function $\theta$, the measure $\gamma$ on $\mathbb G$ and the degree $\deg V$ are those introduced before Lemma \ref{crofton}.
\begin{lemma}\label{medie}
For $0<R<R'$
\[
J_u(R')-J_u(R)=\int_{A(R,R')}u\,\rho^{-d}(1-|\nabla\rho|^2)\,d\tau .
\]
In particular $0\le J_u(R')-J_u(R)\le(\theta(R')-\theta(R))\sup_{A(R,R')}u$.
\end{lemma}
\begin{proof}
Let $I(t)=\int_{V_t}u\,d\tau$. The flux of $u$ through $L_t$ vanishes; by \eqref{quad} and Green's formula $2d\cdot I(t)=2t\int_{L_t}u|\nabla\rho|\,dS$, whereas $I'(t)=\int_{L_t}u|\nabla\rho|^{-1}dS$ for almost every $t$. Hence
\[
J_u'(t)=t^{-d}\int_{L_t}u\,\frac{1-|\nabla\rho|^2}{|\nabla\rho|}\,dS ,
\]
and we integrate. The last statement follows from the same formula for $u=1$.
\end{proof}
\begin{prop}\label{rate}
There is $\varepsilon_0>0$ such that $\theta(R')-\theta(R)\le CR^{-\varepsilon_0}$ for $R'>R\ge1$.
\end{prop}
\begin{proof}
By Lemma \ref{crofton} $\theta(R')-\theta(R)\le\kappa_d(\deg V)\,\gamma(\mathcal E_R)$, where
\[
\mathcal E_R=\{\Lambda\in\mathbb G:\ \Lambda\cap V\cap\{\rho\ge R\}\ne\emptyset\}.
\]

\emph{Distance from the limit set.} Let $T\subset\C^N$ be the tangent cone at infinity, that is, the union of the lines through $0$ whose directions belong to the intersection of the closure of $V$ in $\PP^N$ with the hyperplane at infinity. $T$ is an algebraic cone of pure dimension $n$, and
\[
\mathcal S=\{\Lambda\in\mathbb G:\Lambda\cap T\ne\{0\}\}
\]
is a proper algebraic subset of $\mathbb G$. We identify $\Lambda$ with the orthogonal projector onto $\Lambda$, and we use the Euclidean distance between projectors. Let $\mathsf d(R)=\sup\{\dist(\Lambda,\mathcal S):\Lambda\in\mathcal E_R\}$, with $\mathsf d(R)=0$ if $\mathcal E_R=\emptyset$. Let $\Lambda_j\in\mathcal E_{R_j}$ with $R_j\to\infty$ and $\Lambda_j\to\Lambda$; if $x_j\in\Lambda_j\cap V$ and $|x_j|\ge R_j$, the limit points of $x_j/|x_j|$ are unit vectors of $\Lambda\cap T$, hence $\Lambda\in\mathcal S$. By compactness $\mathsf d(R)\to0$. The function $\mathsf d$ is semialgebraic, by quantifier elimination, and bounded. The closure of the graph of $t\mapsto\mathsf d(1/t)$, $0<t\le1$, is a compact semialgebraic subset of $\R^2$, on which the second coordinate vanishes wherever the first does. By the \L ojasiewicz inequality \cite[Theorem 2.12]{Coste} a positive power of the second coordinate is bounded there by a constant times the first. Hence there is $\varepsilon_1>0$ with $\mathsf d(R)\le CR^{-\varepsilon_1}$.

\emph{Measure of neighborhoods.} We show that there is $\varepsilon_2>0$ with $\gamma(\{\dist(\cdot,\mathcal S)\le\epsilon\})\le C\epsilon^{\varepsilon_2}$ for $0<\epsilon\le1$. We cover $\mathbb G$ with finitely many closed coordinate balls, each contained in a larger affine chart. For $\epsilon$ small the points of $\mathcal S$ at distance at most $\epsilon$ from one of these balls belong to a fixed compact subset of the corresponding chart. In each chart $\mathcal S$ is contained in the zero set of a polynomial $P_1\not\equiv0$ of degree $p_1$, and the condition $\dist(\Lambda,\mathcal S)\le\epsilon$ implies $|P_1|\le C\epsilon$. If $p_1\ge1$, in generic linear coordinates $(z',t)$ we have $P_1=a_*\prod_{i=1}^{p_1}(t-\varrho_i(z'))$ with $a_*\ne0$ constant; hence $|t-\varrho_i(z')|\le C\epsilon^{1/p_1}$ for at least one $i$, and Fubini's theorem gives measure at most $C\epsilon^{2/p_1}$. If $p_1=0$ the set is empty for $\epsilon$ small.

If $\mathsf d(R)=0$ then $\mathcal E_R\subset\mathcal S$, which has measure zero. We conclude with $\varepsilon_0=\varepsilon_1\varepsilon_2$.
\end{proof}

\subsection{Step 3: a Poincar\'e inequality on annuli}\label{s:P}
The result of this subsection is Proposition \ref{P}. The proof follows that of \cite[Proposition 6.2]{M4} for complex germs with an isolated singularity, with the changes due to the geometry at infinity and with an additional parameter $\ell$.

\subsubsection*{Linear projections}
Let $T$ be the tangent cone at infinity of $V$, defined in the proof of Proposition \ref{rate}. A vector $x\ne0$ belongs to $T$ if and only if there are $x_j\in V$ and $t_j\in\C$, $|t_j|\to\infty$, with $x_j/t_j\to x$. Let $\pi=(\zeta,w):\C^N\to\C^{n-1}\times\C$ be linear; the restriction to $V$ is still denoted by $\pi$.
\begin{lemma}\label{proj}
The set of linear maps $\pi$ with the following properties is dense.
\begin{enumerate}[label=(\roman*),nosep]
\item There are $0<c_0\le1\le C_0$ and $\rho_0>0$ with $c_0\rho\le|\pi|\le C_0\rho$ on $V\cap\{\rho\ge\rho_0\}$. The map $\pi:V\to\C^n$ is finite and surjective; let $\mu$ be its degree.
\item The image $B$ of the critical set $Z$ of $\pi$ is empty or an algebraic hypersurface, and $|w|\le K(1+|\zeta|)$ on $B$ for some $K\ge1$.
\item There are an integer $p\ge0$ and a polynomial $\mathcal D\not\equiv0$ on $\C^{n-1}$ such that, if $\mathcal D(\zeta)\ne0$, the set $\{w:(\zeta,w)\in B\}$ has exactly $p$ elements $\mathsf b_1(\zeta),\dots,\mathsf b_p(\zeta)$ and $\prod_{i\ne j}|\mathsf b_i(\zeta)-\mathsf b_j(\zeta)|=|\mathcal D(\zeta)|$.
\end{enumerate}
\end{lemma}
\begin{proof}
(i) Since $\dim T=n$, the condition $\ker\pi\cap T=\{0\}$ holds on a nonempty Zariski open set. If the lower bound were false there would exist $x_j\in V$, $|x_j|\to\infty$, with $\pi(x_j)/|x_j|\to0$, and a limit point of $x_j/|x_j|$ would be a unit vector of $\ker\pi\cap T$. The center of the projection $[x_0:x]\mapsto[x_0:\pi(x)]$ of $\PP^N$ onto $\PP^n$ does not meet the closure of $V$, hence $\pi:V\to\C^n$ is a proper morphism. Its fibers are compact algebraic sets, hence finite; $\pi$ is finite, and its image is a closed algebraic set of dimension $n$, that is, $\C^n$.

(ii) $Z$ is locally the zero set of a determinant that does not vanish identically by Sard's theorem; it is therefore empty or of pure codimension $1$, and the same holds for $B$, since $\pi$ is finite. A linear automorphism of $\C^n$ arbitrarily close to the identity moves the line $\{\zeta=0\}$ off the tangent cone at infinity of $B$, without changing $\ker\pi$. The estimate follows as in (i).

(iii) If $B=\emptyset$ we set $p=0$, $\mathcal D=1$. Otherwise, by (ii), a reduced equation of $B$ is, up to a constant, a monic polynomial in $w$ of degree $p$, with coefficients polynomial in $\zeta$. Since it is reduced, its discriminant $\mathcal D$ (set equal to $1$ if $p=1$) does not vanish identically.
\end{proof}

\begin{lemma}\label{conn}
Let $\pi$ be as in Lemma \ref{proj}. There is a proper algebraic set $F\subset\C^{n-1}$ such that, if $\zeta_0\notin F$ and $s>2K(1+|\zeta_0|)$, the set
\[
S_{\zeta_0}(s)=\{x\in V:\ \zeta(x)=\zeta_0,\ |w(x)|<s\}
\]
is a connected Riemann surface, and $w:S_{\zeta_0}(s)\to\{|w|<s\}$ is a branched covering of degree $\mu$ with branch values among the $\mathsf b_i(\zeta_0)$.
\end{lemma}
\begin{proof}
\emph{Definition of $F$.} Let $Z_1\subset Z$ be the set of critical points of $\zeta:V\to\C^{n-1}$. Since $\pi$ is finite and the projection of $B$ to $\C^{n-1}$ is finite, $\zeta(Z_1)$ is algebraic; by Sard's theorem it is proper. Let $F=\zeta(Z_1)\cup\{\mathcal D=0\}$ and $\mathcal U=\C^{n-1}\setminus F$, which is connected.

\emph{Monodromy.} Let $Y=(\mathcal U\times\C)\setminus B$. The projection $Y\to\mathcal U$ is a locally trivial topological fiber bundle, whose fiber is $\C$ minus the $p$ points $\mathsf b_i(\zeta)$, which are distinct and depend continuously on $\zeta$. The continuous map $\varsigma(\zeta)=(\zeta,2K(1+|\zeta|))$ is a section of it. By the exact sequence of the fiber bundle \cite[Theorem 4.41]{Hatcher} the group $\pi_1(Y,\varsigma(\zeta_0))$ is generated by the images of the fundamental group of the fiber and of $\varsigma_*\pi_1(\mathcal U,\zeta_0)$.

The map $\pi:\pi^{-1}(Y)\to Y$ is an unbranched covering of degree $\mu$. The space $\pi^{-1}(Y)$ is the complement of a proper analytic subset of the connected complex manifold $V$, hence it is connected, and the monodromy is transitive on the sheets. The formula defining $\varsigma$ makes sense on all of $\C^{n-1}$, and its image does not meet $B$ by Lemma \ref{proj}(ii). A closed path in $\varsigma(\mathcal U)$ is therefore null-homotopic in $\C^n\setminus B$, where the covering is defined, and acts trivially. The monodromy of the fiber alone is thus transitive; the curve $\{x\in V:\zeta(x)=\zeta_0\}$, which is smooth, is connected after removing finitely many points, and hence is connected.

\emph{Truncation.} The branch values have modulus at most $K(1+|\zeta_0|)<s/2$. If $s/2<s'<s$, the radial retraction of $\C$ onto $\{|w|\le s'\}$ lifts to the curve, because the covering is unbranched over $\{|w|>s/2\}$. The set $S_{\zeta_0}(s)\cap\{|w|\le s'\}$ is therefore connected, and every other point of $S_{\zeta_0}(s)$ is joined to it by the lift of a radial segment.
\end{proof}

\subsubsection*{A common set}
The $n$-forms $d\zeta^1\wedge\dots\wedge d\zeta^{n-1}\wedge dw$ associated with the projections span the space of constant forms of type $(n,0)$ on $\C^N$. By density we can fix $\pi_1,\dots,\pi_{j_0}$ as in Lemma \ref{proj} whose forms $\varpi_1,\dots,\varpi_{j_0}$ span this space. Let $\tau_j$ be the pull-back to $V$ of the Lebesgue measure of $\C^n$ under $\pi_j$ and let $\mathsf j_j=d\tau_j/d\tau$. If $\xi$ is a unit complex $n$-vector representing $T_xV$, then $\mathsf j_j(x)=|\varpi_j(\xi)|^2$. By compactness
\begin{equation}\label{somma}
c\,\tau\le\sum_{j=1}^{j_0}\tau_j\le C\,\tau .
\end{equation}
\begin{lemma}\label{comune}
For $R$ large the set $G_R=\{x\in A(R/2,2R):\ \mathsf j_j(x)\ge c\text{ for every }j\}$ has measure $\tau(G_R)\ge cR^d$, for a suitable constant $c>0$.
\end{lemma}
\begin{proof}
Each $\pi_j|_T$ is finite, hence it is a local isomorphism on a dense open subset of $T$. Let $B_1$ be the set $B$ relative to $\pi_1$, and let $B_1^\infty$ be its tangent cone at infinity, empty or of dimension $n-1$. We choose a regular point $x_0$ of $T$, $|x_0|=1$, at which all the $\pi_j|_T$ are local isomorphisms and such that $y_0=\pi_1(x_0)\notin B_1^\infty$. Let $U_0$ be a ball centered at $y_0$ whose closure does not contain $0$ and does not meet $B_1^\infty$. For $t\in\C$, $|t|$ large, $tU_0\cap B_1=\emptyset$; the local inverses of $\pi_1$ on $tU_0$ are holomorphic maps $\Phi$, equal in number to the degree of $\pi_1$, and the maps $y\mapsto\Phi(ty)/t$ are bounded on $U_0$ uniformly in $t$, by Lemma \ref{proj}(i).

\emph{Choice of the inverse.} Let $x_j\in V$ and $|t_j|\to\infty$ with $x_j/t_j\to x_0$. Passing to a subsequence, $t_j/|t_j|$ converges to a number $\gamma_0$ of modulus $1$; replacing $x_0$ and $y_0$ with $\gamma_0x_0$ and $\gamma_0y_0$, which have the same properties, we may assume $t_j>0$. By the Cauchy estimates the rescaled inverses are equicontinuous on compact subsets of $U_0$; the one passing through $x_j$ provides $x_j'\in V$ with $\pi_1(x_j')=t_jy_0$ and $x_j'/t_j\to x_0$. Over the half-line $\{Ry_0:R>R_2\}$, with $R_2$ large, the covering $\pi_1$ is trivial, with finitely many continuous sections. For each section $x(R)$ the curve $x(R)/R$ is bounded, and the set of its limit points as $R\to\infty$ is connected and contained in the finite set $T\cap\pi_1^{-1}(y_0)$; hence $x(R)/R$ has a limit. One of the sections contains infinitely many $x_j'$, and for it the limit is $x_0$.

\emph{Conclusion.} Let $\Phi_R$ be the local inverse of $\pi_1$ on $R^{-1}V$, defined on $U_0$, with $\Phi_R(y_0)=x(R)/R$. Every sequence $R_j\to\infty$ has a subsequence along which $\Phi_{R_j}$ converges, with its derivatives, on compact subsets of $U_0$ to a map $\Phi_\infty$ with $\pi_1\circ\Phi_\infty=\mathrm{id}$, image in $T$ and $\Phi_\infty(y_0)=x_0$. Near $y_0$ this is the inverse of $\pi_1|_T$ passing through $x_0$, and it does not depend on the sequence. The formula $\mathsf j_j=|\varpi_j(\xi)|^2$ expresses the densities as continuous functions of the tangent plane, which are positive at $T_{x_0}T$. Hence there are a ball $U_0'$ centered at $y_0$, with closure contained in $U_0$, and a constant $c>0$ such that, for $R$ large, $\Phi_R(U_0')\subset\{1/2<|x|<2\}$ and $\mathsf j_j\ge c$ on $R\,\Phi_R(U_0')$ for every $j$. The measure of the latter set is at least $cR^d\lambda(U_0')$.
\end{proof}

\subsubsection*{The inequality}
We use the following result \cite[Proposition 5.1]{M4}. Let $S$ be a connected Riemann surface and let $q:S\to\{|w|<2R_1\}$ be a proper holomorphic map of degree at most $\mu$, whose branch values are at most $p$ in number, are contained in $\{|w|<R_1\}$ and have mutual distance at least $\delta R_1$, with $0<\delta\le1/4$. Let $da=q^*(d\lambda)$. Then, for every $f\in C^\infty(S)$ with finite Dirichlet energy $\mathcal E_S(f)$,
\begin{equation}\label{fibra}
\inf_{a_0\in\R}\int_S|f-a_0|^2\,da\le C(\mu,p)\,\log(1/\delta)\,R_1^2\,\mathcal E_S(f),
\end{equation}
with $C(\mu,p)$ depending only on $\mu$ and $p$. The Dirichlet energy is that of any conformal metric on $S$. By approximation the inequality holds for locally Lipschitz functions.

\begin{prop}\label{P}
There are $Q\ge8$, $C,c>0$ and $R_*$ such that, for $R>R_*$, $\ell\ge1$ and $f$ locally Lipschitz and bounded on $A(R/Q,QR)$, setting $\mathcal E=\int_{A(R/Q,QR)}|\nabla f|^2d\tau$ and $\osc f=\osc_{A(R/Q,QR)}f$,
\[
\inf_{a_0\in\R}\int_{A(R/4,4R)}|f-a_0|^2\,d\tau\le CR^2(\ell+\log R)\,\mathcal E+C(\osc f)^2R^de^{-c\ell}.
\]
\end{prop}
\begin{proof}
We may assume $\mathcal E<\infty$. We fix one of the projections $\pi_j$ and drop the index in the notation of Lemmas \ref{proj} and \ref{conn}. All constants are independent of $\ell$. The constants approximating $f$ are chosen between the infimum and the supremum of $f$ on $A(R/Q,QR)$.

\emph{Exceptional set.} Let $C_1=4C_0$ and let
\[
\mathcal N=\{\zeta\in\C^{n-1}:\ |\zeta|<C_1R,\ |\mathcal D(\zeta)|<e^{-\ell}\}
\]
if $\mathcal D$ is not constant, and $\mathcal N=\emptyset$ if $\mathcal D$ is constant. In the first case let $p_0\ge1$ be the degree of $\mathcal D$; in suitable linear coordinates $\zeta=(z',t)\in\C^{n-2}\times\C$ we have $\mathcal D=a_*\prod_{i=1}^{p_0}(t-\varrho_i(z'))$, with $a_*\ne0$ constant. On $\mathcal N$ we have $|t-\varrho_i(z')|\le Ce^{-\ell/p_0}$ for at least one $i$, and by Fubini's theorem
\begin{equation}\label{N}
\lambda(\mathcal N)\le CR^{d-4}e^{-2\ell/p_0}.
\end{equation}
If $|\zeta|<C_1R$ and $\zeta\notin\mathcal N$, then $|\mathcal D(\zeta)|\ge c\,e^{-\ell}$, also when $\mathcal D$ is a nonzero constant, and the factors of the product in Lemma \ref{proj}(iii) are at most $CR$; hence
\begin{equation}\label{sep}
|\mathsf b_i(\zeta)-\mathsf b_l(\zeta)|\ge c\,e^{-\ell/2}R^{-M}\qquad(i\ne l),
\end{equation}
with $M$ depending only on $p$.

We fix $c_1>0$ with $c_1\le c_0/8$ and $Kc_1\le c_0/32$, and set $R_1=4(K+1)C_1R$,
\[
U=\Bigl\{|\zeta|<c_1R,\ \frac{c_0R}{16}<|w|<2R_1\Bigr\}\cup\bigl\{|\zeta|<C_1R,\ R_1<|w|<2R_1\bigr\}\subset\C^n
\]
and $\mathcal Z=\{c_1R<|\zeta|<C_1R\}\setminus(\mathcal N\cup F)$. By \eqref{N}, if $\mathcal N\ne\emptyset$, the measure of $\mathcal Z$ is between $cR^{d-2}$ and $CR^{d-2}$ for $R$ large, uniformly in $\ell\ge1$. By Lemma \ref{proj}(i), if $Q$ is large, the parts of $V$ over $U$ and over $\{\zeta\in\mathcal Z,\ |w|<2R_1\}$ are contained in $A(R/Q,QR)$.

\emph{Unbranched region.} On $U$ the Lipschitz function $|w|-K(1+|\zeta|)$ is at least $cR$ for $R$ large, hence $U$ has distance at least $cR$ from $B$. The local inverses of $\pi$ are defined on balls of radius $cR$ centered in $U$ and are bounded by $CR$; by the Cauchy estimates they have bounded derivatives. Since $\pi$ is linear, over $U$ the induced metric is comparable to the pull-back of the flat one. The set $R^{-1}U$ is a fixed connected open set with Lipschitz boundary: in the variables $(|\zeta|,|w|)$ it is the union of two rectangles. It deformation retracts onto a circle, first contracting $\zeta$ to $0$ and then radially in $w$, and therefore has finitely many connected coverings of degree at most $\mu$, on each of which a Poincar\'e inequality holds. Hence for every connected component $U_i$ of $\pi^{-1}(U)$ there is $a_i'\in\R$ with
\begin{equation}\label{s1}
\int_{U_i}|f-a_i'|^2\,d\tau_j\le CR^2\mathcal E .
\end{equation}

\emph{Slices.} Let $\zeta\in\mathcal Z$. For $R$ large $2K(1+|\zeta|)<R_1$; by Lemma \ref{conn} $S_\zeta(2R_1)$ is connected, and the branch values have modulus less than $R_1$. By \eqref{sep} we can apply \eqref{fibra} with $\log(1/\delta)\le C(\ell+\log R)$. Let $a(\zeta)$ be the mean of $f$ on $S_\zeta(2R_1)$ with respect to $da$, the pull-back of the Lebesgue measure under $w$, and let $\mathcal E_\zeta$ be the energy of $f$ on $S_\zeta(2R_1)$; for almost every $\zeta\in\mathcal Z$
\begin{equation}\label{s2}
\int_{S_\zeta(2R_1)}|f-a(\zeta)|^2\,da\le CR^2(\ell+\log R)\,\mathcal E_\zeta .
\end{equation}
The Jacobian of $\zeta:V\to\C^{n-1}$ is bounded, hence $\int_{\mathcal Z}\mathcal E_\zeta\,d\lambda(\zeta)\le C\mathcal E$ by the coarea formula. Moreover $d\tau_j=da\,d\lambda(\zeta)$ outside a set of measure zero.

\emph{Comparison.} Each $U_i$ is a covering of $U$; for $\zeta\in\mathcal Z$ the part of $S_\zeta(2R_1)\cap U_i$ over $\{R_1<|w|<2R_1\}$ has area at least $3\pi R_1^2$ with respect to $da$. We integrate $|a(\zeta)-a_i'|^2\le2|f-a(\zeta)|^2+2|f-a_i'|^2$ over this part and then over $\mathcal Z$. From \eqref{s1} and \eqref{s2}, dividing by $R_1^2$,
\[
\int_{\mathcal Z}|a(\zeta)-a_i'|^2\,d\lambda(\zeta)\le C(\ell+\log R)\,\mathcal E,\qquad R^{d-2}|a_i'-a_l'|^2\le C(\ell+\log R)\,\mathcal E .
\]
Let $a^{(j)}=a_1'$. Since $\tau_j(U_i)\le CR^d$ and the slices have area at most $CR^2$, the integral of $|f-a^{(j)}|^2$ with respect to $\tau_j$ over $U$ and over $\{\zeta\in\mathcal Z,\ |w|<2R_1\}$ is at most $CR^2(\ell+\log R)\mathcal E$.

A point of $A(R/4,4R)$ satisfies $|\zeta|,|w|<C_1R$ and $|\pi|\ge c_0R/4$. If $|\zeta|<c_1R$ then $|w|>c_0R/8$, and the point lies over $U$. Otherwise it lies over $\{\zeta\in\mathcal Z,\ |w|<2R_1\}$, or over $\mathcal N$, or in a set of measure zero. The part over $\mathcal N$ is empty if $\mathcal D$ is constant; otherwise, by \eqref{N}, it has $\tau_j$-measure at most $CR^{d-2}e^{-2\ell/p_0}$. Hence
\begin{equation}\label{s3}
\int_{A(R/4,4R)}|f-a^{(j)}|^2\,d\tau_j\le CR^2(\ell+\log R)\,\mathcal E+C(\osc f)^2R^de^{-c\ell}.
\end{equation}

\emph{Summation.} We choose $Q$ valid for all the projections. On $G_R$ we have $\tau\le C\tau_j$ for every $j$; by Lemma \ref{comune} and \eqref{s3} the quantity $R^d|a^{(j)}-a^{(1)}|^2$ is at most $C$ times the right-hand side of \eqref{s3}. Since $\tau_j(A(R/4,4R))\le CR^d$, \eqref{s3} holds with $a^{(1)}$ in place of $a^{(j)}$. We sum over $j$ and use \eqref{somma}.
\end{proof}
\begin{oss}[The logarithmic factor]
For $V=\{xy=1\}\subset\C^3$, with coordinates $(x,y,z)$, the tangent cone at infinity is the pair of planes $\{xy=0\}$. A function of $\log|x|$ equal to $1$ for $|x|\ge R^{1/2}$, to $-1$ for $|x|\le R^{-1/2}$ and linear in $\log|x|$ between these values has energy at most $CR^2/\log R$ on $A(R/Q,QR)$, and takes the values $1$ and $-1$ on subsets of $A(R/4,4R)$ of measure at least $cR^4$. The term $\log R$ in Proposition \ref{P} therefore cannot be replaced by one of lower order.
\end{oss}

\subsection{Steps 4--5: an upper bound in terms of the median}\label{s:H}
In this subsection $u>0$ is harmonic on $V$ and $R$ is large. The constants do not depend on $u$. Let $m_R$ be a median of $\log u$ on $A(R/4,4R)$ with respect to $\tau$. By \eqref{vol} and Lemma \ref{comune} the measure of this annulus is between $cR^d$ and $CR^d$.
\begin{lemma}\label{coda}
For $k\ge1$
\[
\tau\bigl(\{x\in A(R/4,4R):\ |\log u(x)-m_R|\ge k\}\bigr)\le CR^d\,\frac{\log R+\log(2k)}{k^2}.
\]
\end{lemma}
\begin{proof}
Let $\chi$ be a Lipschitz function of $\rho$, equal to $1$ on $A(R/Q,QR)$, with compact support in $A(R/2Q,2QR)$, and with $|\nabla\chi|\le C/R$. With the test function $\chi^2/u$ we obtain
\[
\int\chi^2|\nabla\log u|^2d\tau\le4\int|\nabla\chi|^2d\tau\le CR^{d-2}.
\]
Let $f=\max\{-k,\min\{k,\log u-m_R\}\}$, which has oscillation at most $2k$ and median $0$ on $D=A(R/4,4R)$. We apply Proposition \ref{P} with $\ell=1+C'\log(2k)$, where $C'$ is such that $k^2e^{-c\ell}\le1$: there is $a_0$ with $\int_D|f-a_0|^2d\tau\le CR^d(\log R+\log(2k))$. The sets $\{f\ge0\}$ and $\{f\le0\}$ have measure at least $\tau(D)/2$; on one of the two $|f-a_0|\ge|a_0|$, hence $a_0^2\tau(D)\le2\int_D|f-a_0|^2d\tau$. The estimate thus holds also for $\int_Df^2d\tau$, and we conclude by Chebyshev's inequality.
\end{proof}

For $0\le\eta\le1$ let $D_\eta=A\bigl(R/(2+2\eta),(2+2\eta)R\bigr)$; hence $D_0=A(R/2,2R)$ and $D_1=A(R/4,4R)$.
\begin{lemma}\label{moser}
There is $\nu>0$, depending only on $d$, such that for $0<\vartheta\le1$ and $0\le\eta'<\eta\le1$
\[
\sup_{D_{\eta'}}u^\vartheta\le\frac C{(\eta-\eta')^\nu R^d}\int_{D_\eta}u^\vartheta\,d\tau .
\]
\end{lemma}
\begin{proof}
Let $\sigma=d/(d-2)$. For $q>0$, $q\ne1$, and $\chi$ Lipschitz with compact support, the test function $\chi^2u^{q-1}$ gives
\[
\int\chi^2|\nabla u^{q/2}|^2d\tau\le\frac{q^2}{(q-1)^2}\int u^q|\nabla\chi|^2d\tau .
\]
By the Sobolev inequality of Michael and Simon (\cite[Theorem 2.1]{MS}; see also \cite[Theorem 1]{Brendle}), since $V$ is minimal and $d>2$, $\bigl(\int|f|^{2\sigma}d\tau\bigr)^{1/\sigma}\le C\int|\nabla f|^2d\tau$ for every Lipschitz $f$ with compact support. With $f=\chi u^{q/2}$ and $\chi$ a function of $\rho$ equal to $1$ on $D_{\eta'}$ and supported in $D_\eta$,
\begin{equation}\label{passo}
\Bigl(R^{-d}\int_{D_{\eta'}}u^{q\sigma}d\tau\Bigr)^{1/\sigma}\le\frac C{(\eta-\eta')^2}\Bigl(1+\frac{q^2}{(q-1)^2}\Bigr)R^{-d}\int_{D_\eta}u^q\,d\tau .
\end{equation}
We set $\vartheta'=\vartheta$ or $\vartheta'=\vartheta\sigma^{-1/2}$, in such a way that the exponents $q_i=\vartheta'\sigma^i$, $i\ge0$, satisfy $|\log q_i|\ge\frac14\log\sigma$. At least one of the two choices is possible, because the logarithms of the two progressions alternate at distance $\frac12\log\sigma$. The factors $q_i^2/(q_i-1)^2$ are then bounded by a constant depending only on $d$. Iterating \eqref{passo} with the exponents $q_i$ on the sets $D_{\eta_i}$, $\eta_i=\eta'+2^{-i}(\eta-\eta')$, and raising to the power $\vartheta'$, we obtain
\[
\sup_{D_{\eta'}}u^{\vartheta'}\le\frac C{(\eta-\eta')^{d}R^d}\int_{D_\eta}u^{\vartheta'}d\tau ,
\]
because $\sum_i\sigma^{-i}=d/2$ and $\sum_ii\,\sigma^{-i}<\infty$. If $\vartheta'=\vartheta\sigma^{-1/2}$ we raise to the power $\sigma^{1/2}$ and use H\"older's inequality. The statement holds with $\nu=d\sigma^{1/2}$.
\end{proof}

\begin{prop}\label{Harn}
We have $\displaystyle\sup_{A(R/2,2R)}\log u\le m_R+C\sqrt{\log R}$.
\end{prop}
\begin{proof}
We adapt the argument of the proof of \cite[Theorem 4]{BG}, with Lemma \ref{coda} in place of the estimate for the mean oscillation of the logarithm. Let $v=ue^{-m_R}$, $\phi(\eta)=\sup_{D_\eta}\log v$ and $\Xi(\eta)=(\log R)^{-1/2}\max\{\phi(\eta),0\}$. We show that, for $0\le\eta'<\eta\le1$,
\begin{equation}\label{it}
\Xi(\eta')\le\tfrac34\Xi(\eta)+C(\eta-\eta')^{-2\nu}.
\end{equation}
Let $\phi=\phi(\eta)$ and $\varkappa=\Xi(\eta)$. If $\varkappa\le C_2(\eta-\eta')^{-2\nu}$, with $C_2$ to be chosen, \eqref{it} follows from the monotonicity of $\Xi$. Otherwise $\phi=\varkappa\sqrt{\log R}\ge\varkappa$ and, by Lemma \ref{coda} with $k=\phi/2$,
\[
R^{-d}\tau\bigl(\{x\in D_\eta:\ \log v(x)>\phi/2\}\bigr)\le C\,\frac{\log R+\log\phi}{\varkappa^2\log R}\le\frac{C_3}\varkappa=:g .
\]
Let $\vartheta=(2/\phi)\log(1/g)$. If $C_2$ is large we have $g<1$ and $0<\vartheta\le1$. Since $e^{\vartheta\phi}g=e^{\vartheta\phi/2}$,
\[
R^{-d}\int_{D_\eta}v^\vartheta\,d\tau\le Ce^{\vartheta\phi/2}+e^{\vartheta\phi}g\le Ce^{\vartheta\phi/2},
\]
and from Lemma \ref{moser}
\[
\phi(\eta')\le\frac\phi2+\frac1\vartheta\log\frac C{(\eta-\eta')^\nu}=\frac\phi2\Bigl(1+\frac{\log\bigl(C(\eta-\eta')^{-\nu}\bigr)}{\log(\varkappa/C_3)}\Bigr)\le\frac34\phi ,
\]
if $\varkappa/C_3\ge C^2(\eta-\eta')^{-2\nu}$, which holds for $C_2$ large. This proves \eqref{it}. Now let $\eta_0=0$ and $\eta_{i+1}=\eta_i+\frac6{\pi^2}(i+1)^{-2}$, so that $\eta_i<1$. Iterating \eqref{it}
\[
\Xi(0)\le\Bigl(\frac34\Bigr)^i\Xi(1)+C\sum_{l<i}\Bigl(\frac34\Bigr)^l(l+1)^{4\nu}.
\]
$\Xi(1)$ is finite, because $u$ is continuous on the compact closure of $D_1$. Letting $i\to\infty$ we obtain $\Xi(0)\le C$.
\end{proof}
\begin{lemma}\label{shift}
We have $|m_{2R}-m_R|\le C\sqrt{\log R}$ and $e^{m_R}\le C\,J_u(4R)$.
\end{lemma}
\begin{proof}
The annulus $A(R/2,4R)$ is contained in those on which $m_R$ and $m_{2R}$ are defined, and has measure at least $cR^d$ by Lemma \ref{comune}. By Lemma \ref{coda} with $k=C'\sqrt{\log R}$ and $C'$ large, there is a point of it at which $\log u$ has distance at most $k$ from both medians. For the second estimate, $u\ge e^{m_R}$ on a subset of $A(R/4,4R)\subset V_{4R}$ of measure at least $cR^d$.
\end{proof}

\subsection{Steps 6--7: conclusion}\label{s:D}
\begin{proof}[Proof of Theorem \ref{C0}{\rm(i)}]
Adding a constant we may assume $u>0$.

\emph{Cases $n=1$ and $n=N$.} If $n=1$, let $\chi_R$ be equal to $1$ on $V_R$, to $0$ outside $V_{R^2}$ and to $2-\log\rho/\log R$ elsewhere. From \eqref{vol} it follows that $\int|\nabla\chi_R|^2d\tau\le C/\log R$, and the test function $\chi_R^2/u$ gives $\int\chi_R^2|\nabla\log u|^2d\tau\le4\int|\nabla\chi_R|^2d\tau\to0$. If $n=N$, $V=\C^N$ and the result is classical.

\emph{Case $2\le n<N$.} Let $R$ be large. By Proposition \ref{Harn} and Lemma \ref{shift}, applied twice to pass from $m_R$ to $m_{R/4}$,
\[
\sup_{A(R,2R)}u\le e^{m_R+C\sqrt{\log R}}\le e^{m_{R/4}+C\sqrt{\log R}}\le C\,J_u(R)\,e^{C\sqrt{\log R}} .
\]
From Lemma \ref{medie} and Proposition \ref{rate}
\[
J_u(2R)\le\bigl(1+CR^{-\varepsilon_0}e^{C\sqrt{\log R}}\bigr)J_u(R).
\]
For $R=2^jR_0$, with $R_0$ fixed, the series $\sum_j2^{-\varepsilon_0j}e^{C\sqrt j}$ converges; hence $J_u$ is bounded on $(1,\infty)$. Let $x_0\in V$ and $r=\max\{1,\rho(x_0)\}$. From Lemma \ref{media} on the ball with center $x_0$ and radius $r$, contained in $\{\rho<3r\}$, it follows that $u(x_0)\le CJ_u(3r)$. The function $u$ is therefore bounded, and by Theorem \ref{A1} it is constant.
\end{proof}
\begin{proof}[Proof of Theorem \ref{C0}{\rm(ii)}]
Let $n\ge2$. The Sobolev inequality used in Lemma \ref{moser} implies that compact sets with nonempty interior have positive capacity; hence $V$ is nonparabolic and has a minimal positive Green function $\mathsf g(x,y)$ \cite[Theorem 5.1]{Grigoryan}. Let $x_0\in V$ and let $(y_j)$ be a sequence in $V$ that leaves every compact set. The functions $\mathsf g(\cdot,y_j)/\mathsf g(x_0,y_j)$ are harmonic and positive on every compact set for $j$ large, and are equal to $1$ at $x_0$; by the local Harnack inequality and interior elliptic estimates, a subsequence converges uniformly on compact sets to a positive harmonic function on $V$, which by part (i) is constant, and hence equal to $1$. The same holds for every subsequence of $y_j$; thus $\mathsf g(\cdot,y)/\mathsf g(x_0,y)\to1$ uniformly on compact sets as $y\to\infty$. The Martin boundary (\cite{Martin}; for diffusion operators with finite Green function on a manifold see \cite[Section 2.2]{BP}) consists of the equivalence classes of sequences that leave every compact set and along which these quotients converge, and is therefore a point.
\end{proof}
\begin{oss}[Where algebraicity is used]
Besides \eqref{vol} and Theorem \ref{A1}, the algebraicity of $V$ is used in Proposition \ref{P}, to control the position and the separation of the branch values, and in Proposition \ref{rate}. The mere convergence of $\theta$ would not suffice for this proof, which requires the convergence of the series $\sum_j(\theta(2^{j+1})-\theta(2^j))\,e^{C\sqrt j}$.
\end{oss}

\section{Varieties with singularities}\label{s:sing}
In this section Theorem \ref{A1} and Theorem \ref{B1} are extended to a class of singular affine algebraic varieties. Let $W\subset\C^N$ be an irreducible affine algebraic variety, of complex dimension $n\ge1$, with singular locus $\mathcal A$. Let $W^*=W\setminus\mathcal A$ be the regular part, with the induced metric. The notation of Section \ref{s:prel} is used with $W^*$ in place of $V$; in particular $\tau$ is the Riemannian measure of $W^*$, $\omega$ its K\"ahler form and $\beta=2\omega$. Let $d=2n$ and
\[
W_r=W^*\cap\{\rho<r\},\qquad M_u(r)=\sup_{W_r}|u| .
\]
We consider the two assumptions
\begin{enumerate}[label=(\alph*),nosep]
\item $\mathcal A$ is finite;
\item $\dim_\C\mathcal A\le n-3$.
\end{enumerate}
\begin{teorema}\label{T}
Let $W$ be as above, with {\rm(a)} or {\rm(b)}, and let $u$ be a harmonic function on $W^*$, bounded near every point of $\mathcal A$.
\begin{enumerate}[label=(\roman*),nosep]
\item If $\liminf_{r\to\infty}M_u(r)/\log r<\infty$, then $u$ is pluriharmonic.
\item If $\liminf_{r\to\infty}M_u(r)/\log r=0$, then $u$ is constant.
\end{enumerate}
\end{teorema}
\begin{cor}\label{dimsing}
Under the same assumptions, let $f:\widetilde W\to W$ be a proper algebraic resolution of singularities, which is an isomorphism over $W^*$, and let $X$ be a smooth projective compactification of $\widetilde W$ such that $X\setminus\widetilde W$ is a simple normal crossing divisor. The harmonic functions $u$ on $W^*$ with $|u|\le C_u\log(2+\rho)$ form a real vector space of dimension $1+b_1(\widetilde W)-b_1(X)$.
\end{cor}
Assumption (a) covers, in every dimension, the varieties with isolated singularities; for $n=2$ it therefore covers all normal surfaces. Assumption (b) allows singular loci of positive dimension if $n\ge4$. The cases $\dim_\C\mathcal A=n-2$ with $n\ge3$ and $\dim_\C\mathcal A=n-1$ with $n\ge2$ remain excluded. In particular, for $n\ge3$ a normal variety does not satisfy the assumptions in general: an example is $\{xy=z^2\}\times\C$, singular along a line. A point of $\mathcal A$ may belong to several branches of $W$, and $u$ is not required to have a single limit there.
\begin{oss}\label{nec}
The boundedness of $u$ near $\mathcal A$ is necessary, if growth is measured only away from $\mathcal A$. On the cone $\{xy=z^2\}\subset\C^3$ the function $\rho^{-2}$ is harmonic outside the origin, tends to zero at infinity and is not pluriharmonic. It is moreover positive and nonconstant: Theorem \ref{C0}(i) does not extend either to positive harmonic functions on $W^*$ without assumptions near $\mathcal A$.
\end{oss}

\subsection{Structure of the proof}
For $n\ge2$ we repeat on $W^*$ the steps of the proof of Theorem \ref{A1}, with cutoff functions vanishing near $\mathcal A$.
\begin{enumerate}[label=Step~\arabic*.,leftmargin=*]
\item \emph{Energy of $u$ near $\mathcal A$.} Lemma \ref{E} shows that $|\nabla u|^2$ is integrable up to $\mathcal A$ and estimates its integral on tubular neighborhoods.
\item \emph{Energy of $d\dc u$ near $\mathcal A$.} Lemma \ref{O} gives the analogous estimate for $|d\dc u|^2$.
\item \emph{Formulas of Section \ref{s:A} on $W^*$.} By these estimates the errors due to the cutoff functions tend to zero, and Propositions \ref{monH} and \ref{nonplu} and Lemmas \ref{diff} and \ref{en} hold on $W^*$.
\item \emph{Conclusion.} Part (i) follows from Proposition \ref{nonplu}. For part (ii) we use the algebraic curves of Proposition \ref{plu}, and for Corollary \ref{dimsing} we apply the proof of Theorem \ref{B1} to $\widetilde W$.
\end{enumerate}

\subsection{Cutoff functions}
Let $n\ge2$ and let $m$ be the real dimension of $\mathcal A$, that is, the maximum of the dimensions of its irreducible components, with $m=0$ in case (a). If $\mathcal A=\emptyset$ the results of Sections \ref{s:A} and \ref{s:B} apply directly; let $\mathcal A\ne\emptyset$. We set $q=d-m$; hence $q=d\ge4$ in (a) and $q\ge6$ in (b). We fix a closed ball $\mathcal B\subset\C^N$. In the following estimates the constants may also depend on $\mathcal B$ and on the supremum of $|u|$ on a larger ball, but not on the parameters $\delta$, $b$, $\epsilon$.

For every $p\in\C^N$ and $b>0$
\begin{equation}\label{volsing}
\tau(W^*\cap B(p,b))\le Cb^d ,
\end{equation}
with $C$ depending only on $W$: indeed the sum of the Jacobians of the orthogonal projections of $W^*$ onto the coordinate planes of complex dimension $n$ is equal to $1$, and almost every fiber of each of them has at most $\deg W$ isolated points.

For $0<\delta\le1$ the set of points of $\mathcal A$ at distance at most $3$ from $\mathcal B$ is covered by at most $C\delta^{-m}$ balls of radius $\delta$. Indeed, if $p$ belongs to an irreducible component of $\mathcal A$ of real dimension $m'$, the measure of this component in $B(p,\delta)$ is at least $c\,\delta^{m'}$, by the monotonicity of the volume ratio \cite[Ch. III, \S5 and \S7]{Demailly}, and its measure in every fixed ball is finite; we consider a maximal set of points at mutual distance at least $\delta$ on each component and sum over the components, using $\delta^{-m'}\le\delta^{-m}$.

Regularizing by convolution at scale $\delta/2$ the characteristic function of $\{\dist(\cdot,\mathcal A)>2\delta\}$ we obtain a function $\xi_\delta\in C^\infty(\C^N)$ with $0\le\xi_\delta\le1$, $\xi_\delta=0$ where $\dist(\cdot,\mathcal A)<\delta$, $\xi_\delta=1$ where $\dist(\cdot,\mathcal A)>3\delta$ and derivatives of order $j$ bounded by $C_j\delta^{-j}$. Let $T_\delta=\{x\in W^*\cap\mathcal B:\dist(x,\mathcal A)\le3\delta\}$. By \eqref{volsing} and the covering
\begin{equation}\label{tubo}
\tau(T_\delta)\le C\delta^q .
\end{equation}
For a smooth function $g$ on $\C^N$ the Laplacian of the restriction to $W^*$ is the trace of the Hessian of $g$ on the tangent space, because $W^*$ is minimal, and $d\dc(g|_{W^*})$ is the restriction of $d\dc g$. The norms of both are therefore bounded by the norm of the Hessian of $g$ in $\C^N$, up to a constant.

\subsection{Steps 1--2: estimates near the singular locus}
\begin{lemma}\label{E}
Let $u$ be as in Theorem \ref{T}. Then $|\nabla u|^2$ is locally integrable up to $\mathcal A$ and, as $\delta\to0$,
\[
\int_{T_\delta}|\nabla u|^2d\tau=
\begin{cases}o(\delta^{d-2})&\text{in {\rm(a)}},\\ O(\delta^{q-2})&\text{in {\rm(b)}}.\end{cases}
\]
Moreover $\int_{W^*\cap B(p,b)}|\nabla u|^2d\tau\le Cb^{d-2}$ for $p\in\mathcal B$ and $0<b\le1$.
\end{lemma}
\begin{proof}
Let $\psi\in C_c^\infty(\C^N)$. The test function $u\psi^2\xi_\delta^2$ gives $\int\psi^2\xi_\delta^2|\nabla u|^2d\tau\le4\int u^2|\nabla(\psi\xi_\delta)|^2d\tau$. By \eqref{tubo} $\int|\psi|^2|\nabla\xi_\delta|^2d\tau\le C\delta^{q-2}\to0$, and by Fatou's lemma
\[
\int\psi^2|\nabla u|^2d\tau\le4\int u^2|\nabla\psi|^2d\tau .
\]
Choosing $\psi=1$ on $B(p,b)$, vanishing outside $B(p,2b)$ and with $|\nabla\psi|\le C/b$, the last statement follows from \eqref{volsing}. The same estimate holds, with another constant, for $p$ at distance at most $3$ from $\mathcal B$. In (b) we sum over the $C\delta^{-m}$ balls of radius $4\delta$ covering $T_\delta$.

Now let $\mathcal A$ be finite. For $g\in C_c^\infty(\C^N)$
\begin{equation}\label{u2}
\int u^2\Delta g\,d\tau=2\int g|\nabla u|^2d\tau .
\end{equation}
The identity holds for $g\,\xi_\delta$, which has compact support in $W^*$, because $\Delta u^2=2|\nabla u|^2$; the terms with derivatives of $\xi_\delta$ are at most $C\delta^{-2}\tau(T_\delta)\le C\delta^{d-2}$ and tend to zero.

Let $p\in\mathcal A$, $\varrho=|x-p|$ and, for $\epsilon>0$, $G_\epsilon=(\varrho^2+\epsilon^2)^{(2-d)/2}$. We have
\[
\Delta G_\epsilon=-d(d-2)(\varrho^2+\epsilon^2)^{-d/2}\Bigl(1-\frac{\varrho^2|\nabla\varrho|^2}{\varrho^2+\epsilon^2}\Bigr)\le0 .
\]
We apply \eqref{u2} to $g=\psi G_\epsilon$, with $\psi\ge0$ equal to $1$ near $p$. The term $\psi\Delta G_\epsilon$ is nonpositive, and the others are supported away from $p$ and are bounded uniformly in $\epsilon$. Letting $\epsilon\to0$ we obtain $\int_{\{\varrho<b_0\}}\varrho^{2-d}|\nabla u|^2d\tau<\infty$ for some $b_0>0$. Hence, as $b\to0$,
\[
\int_{\{\varrho<b\}}|\nabla u|^2d\tau\le b^{d-2}\int_{\{\varrho<b\}}\varrho^{2-d}|\nabla u|^2d\tau=o(b^{d-2}).\qedhere
\]
\end{proof}
\begin{lemma}\label{O}
Let $\Omega=d\dc u$ and $\alpha=du\wedge\dc u$, and let $c_n'$ be the constant of Lemma \ref{HR}. Then $|\Omega|^2$ is locally integrable up to $\mathcal A$ and, for every $g\in C_c^\infty(\C^N)$,
\begin{equation}\label{LJf}
c_n'\int g\,|\Omega|^2d\tau=\int\alpha\wedge d\dc g\wedge\beta^{n-2}.
\end{equation}
Moreover, as $\delta\to0$,
\[
\int_{T_\delta}|\Omega|^2d\tau=
\begin{cases}o(\delta^{d-4})&\text{in {\rm(a)}},\\ O(\delta^{q-4})&\text{in {\rm(b)}}.\end{cases}
\]
\end{lemma}
\begin{proof}
For $g\,\xi_\delta$ in place of $g$, \eqref{LJf} follows from Lemma \ref{HR} and two integrations by parts on $W^*$. Since $|\alpha|\le C|\nabla u|^2$, the terms with derivatives of $\xi_\delta$ are at most $C\delta^{-2}\int_{T_\delta}|\nabla u|^2d\tau$, that is, $o(\delta^{d-4})$ in (a) and $O(\delta^{q-4})$ in (b); in both cases they tend to zero. If $g\ge0$ is equal to $1$ on a given compact set, Fatou's lemma gives the integrability of $|\Omega|^2$ on this compact set. For arbitrary $g$ we can then pass to the limit by dominated convergence.

Let $g\ge0$ be equal to $1$ on $B(p,b)$ and vanish outside $B(p,2b)$, with second derivatives bounded by $Cb^{-2}$. From \eqref{LJf} it follows that
\[
\int_{W^*\cap B(p,b)}|\Omega|^2d\tau\le Cb^{-2}\int_{W^*\cap B(p,2b)}|\nabla u|^2d\tau .
\]
In (a) we take $p\in\mathcal A$ and $b=4\delta$ and use Lemma \ref{E}. In (b) the right-hand side is at most $Cb^{d-4}$, and we sum over the covering with $b=4\delta$.
\end{proof}

\subsection{Step 3: the monotonicity formulas on the regular part}\label{pass}
In this subsection $n\ge2$, and $H_u$ and $K_u$ are defined as in Section \ref{s:A}, with integrals over $W_r$.

\emph{Proposition \ref{monH}.} In the proof of Lemma \ref{LJ}, with $\Psi=\alpha$ and $k=n-1$, the smoothness of the variety is used only in the identity
\[
\int \varsigma(\rho^2)\,d\dc\alpha\wedge\beta^{n-2}=\int\alpha\wedge d\dc\varsigma(\rho^2)\wedge\beta^{n-2},
\]
with $\varsigma$ a smooth function of one variable approximating $(t-\,\cdot\,)_+$. This is \eqref{LJf} with $g=\varsigma(\rho^2)$, because $d\dc\alpha\wedge\beta^{n-2}=c_n'|\Omega|^2d\tau$ by Lemma \ref{HR}. Since $|\nabla u|^2$ and $|\Omega|^2$ are locally integrable up to $\mathcal A$, by the coarea formula $f_1$ is locally absolutely continuous and $f_2$ is defined for almost every $t$ and locally integrable. If the functions $\varsigma$ are obtained from $(t-\,\cdot\,)_+$ by convolution, at every Lebesgue point $t$ of $f_2$ the limit gives the identity for $f_2(t)-f_1(t)$ in the proof of Lemma \ref{LJ}; the rest of that proof is unchanged. Proposition \ref{monH} therefore holds on $W^*$.

\emph{Lemma \ref{en}.} We insert the factor $\xi_\delta$ in the two integrations by parts. In the first, where $\Delta u=0$ is used with the test function $w\chi^2u$, the error is at most
\[
\frac C\delta\Bigl(\int_{T_\delta}|\nabla u|^2d\tau\Bigr)^{1/2}\tau(T_\delta)^{1/2}\le C\delta^{q-2}.
\]
In the second, where the superharmonicity of $w$ is used with the test function $\chi^2u^2$, it is at most $C\delta^{-1}\tau(T_\delta)\le C\delta^{q-1}$. Both tend to zero. The volume estimate is \eqref{volsing}.

\emph{Inequality \eqref{inc}.} Let $d\ge6$. With $\Sigma$ and $X_0=\rho\nabla\rho$ as in the proof of Proposition \ref{monO}, we integrate over $W^*$ the divergence of the field dual to $\xi_\delta\,\eta(\rho)\,\Sigma(X_0,\cdot)$, where $\eta$ is smooth, with compact support and constant near $0$. The term with $\nabla\xi_\delta$ is at most $C\delta^{-1}\int_{T_\delta}|\Omega|^2d\tau$, that is, $o(\delta^{d-5})$ in (a) and $O(\delta^{q-5})$ in (b), and tends to zero. Hence
\[
-\int\eta'(\rho)\,\Sigma(X_0,\nabla\rho)\,d\tau=\Bigl(\frac d2-2\Bigr)\int\eta(\rho)|\Omega|^2d\tau .
\]
Let $\mathcal F(r)=\int_{\{\rho=r\}}\Sigma(X_0,\nabla\rho)|\nabla\rho|^{-1}dS$ and $\mathcal G(r)=\int_{W_r}|\Omega|^2d\tau$. By the coarea formula $\mathcal F$ is integrable on bounded intervals, because $|\Sigma(X_0,\nabla\rho)|\le C\rho|\Omega|^2$, and $\mathcal G$ is locally absolutely continuous on $[0,\infty)$ with $\mathcal G(0)=0$; the identity becomes $-\int_0^\infty\eta'\mathcal F\,dr=(\frac d2-2)\int_0^\infty\eta\,\mathcal G'dr$. The functions $\eta$ supported in $(0,\infty)$ give $\mathcal F=(\frac d2-2)\mathcal G+c_*$ almost everywhere, with $c_*$ constant. Substituting and integrating by parts, for every $\eta$ we obtain $c_*\eta(0)=0$; hence $c_*=0$. This is the flux identity of the proof of Proposition \ref{monO}. From this we deduce \eqref{Kprimo} and \eqref{inc}.

Let $d=4$. Then (a) holds, and $K_u(r)=\int_{W_r}|\Omega|^2d\tau$ is nondecreasing. Since $\Omega$ is primitive of type $(1,1)$ and $n=2$, its eigenvalues in the basis of the proof of Lemma \ref{HR} are opposite; hence $|\iota_Y\Omega|^2=\frac12|Y|^2|\Omega|^2$ for every tangent vector $Y$. Since $|\nabla\rho|\le1$, \eqref{inc} holds again.

\emph{Lemma \ref{diff}.} We apply Stokes' formula to the form $\chi\,\xi_\delta\,\dc u\wedge\Omega\wedge\omega^{n-2}$, which has compact support in $W^*$. The error is at most
\[
\frac C\delta\Bigl(\int_{T_\delta}|\nabla u|^2d\tau\Bigr)^{1/2}\Bigl(\int_{T_\delta}|\Omega|^2d\tau\Bigr)^{1/2}=
\begin{cases}o(\delta^{d-4})&\text{in (a)},\\ O(\delta^{q-4})&\text{in (b)},\end{cases}
\]
and tends to zero. The rest of the proof uses only \eqref{inc} and the Cauchy--Schwarz inequality.

\emph{Proposition \ref{nonplu}.} The proof uses only Proposition \ref{monH}, Lemmas \ref{diff} and \ref{en}, the monotonicity of $H_u$ and $K_u$ and the coarea formula. It therefore holds on $W^*$.

\subsection{Step 4: conclusion}
\begin{proof}[Proof of Theorem \ref{T}]
\emph{Part {\rm(i)}.} If $n=1$ every harmonic function is pluriharmonic. If $n\ge2$ we apply Proposition \ref{nonplu} on $W^*$.

\emph{Part {\rm(ii)}.} By part (i) $u$ is pluriharmonic. Let $x_0\in W^*$ and let $\mathsf L\subset T_{x_0}W^*$ be a complex line. As in the proof of Proposition \ref{plu} we choose an irreducible algebraic curve $\Gamma\subset W$, smooth at $x_0$ and tangent to $\mathsf L$. It is not contained in $\mathcal A$, hence $\Gamma\cap\mathcal A$ is finite. Let $\varphi:S\setminus P\to\Gamma$ be its normalization, where $S$ is the normalization of the projective closure of $\Gamma$ and $P$ is the finite set of points at infinity. The function $u\circ\varphi$ is harmonic outside the finite set $\varphi^{-1}(\mathcal A)$ and is bounded near each of its points; it therefore extends to a harmonic function on $S\setminus P$. As in Proposition \ref{plu}, it is constant, and $du_{x_0}$ vanishes on $\mathsf L$. Since $W$ is irreducible, $W^*$ is connected, and $u$ is constant.
\end{proof}
\begin{proof}[Proof of Corollary \ref{dimsing}]
We write $\rho$ also for $\rho\circ f$, which is a proper function on $\widetilde W$. Let $u$ be harmonic on $W^*$ with $|u|\le C_u\log(2+\rho)$. By Theorem \ref{T} it is pluriharmonic. Regarded on $\widetilde W$, it is pluriharmonic outside the proper analytic subset $f^{-1}(\mathcal A)$ and locally bounded. By \cite[Ch. I, Theorem 5.24]{Demailly} $u$ and $-u$ extend to plurisubharmonic functions on $\widetilde W$; the sum of the extensions vanishes almost everywhere, hence everywhere, and $u$ extends to a pluriharmonic function on $\widetilde W$. Conversely, every pluriharmonic function on $\widetilde W$ bounded in modulus by $C_u\log(2+\rho)$ restricts to a harmonic function on $W^*$ with the same property. The space of these pluriharmonic functions is determined as in the proof of Theorem \ref{B1}, with $\widetilde W$ and $X$ in place of $V$ and $\Vb$: Lemmas \ref{Loj}, \ref{coeff} and \ref{gysin} and Proposition \ref{iso} use only the algebraic structure of $\widetilde W$, the compactness of $X$ and the fact that $\rho$ is proper and $\rho^2$ is the sum of the squared moduli of regular functions on $\widetilde W$. By the last property $(1+\rho^2)^{-1}$, extended by $0$ to $X\setminus\widetilde W$, is continuous and semialgebraic, as required in the proof of Lemma \ref{Loj}.
\end{proof}
\begin{es}
(a) Let $W$ be the affine cone over a smooth irreducible projective variety $Y$, with singular vertex. A resolution $\widetilde W$ is the total space of the tautological bundle over $Y$, and $X$ is the bundle of projective lines compactifying it. Both have the same first Betti number as $Y$, hence the functions of Corollary \ref{dimsing} are constant.

(b) Let $W=\{x_1x_2=x_3x_4\}\times\{ab=1\}\subset\C^4\times\C^2$. We have $n=4$ and the singular locus has dimension $1$. The first factor has a simply connected resolution, given by the tautological bundle over the quadric $\PP^1\times\PP^1$; hence $b_1(\widetilde W)=1$ and $b_1(X)=0$, and the space of Corollary \ref{dimsing} is generated by the constants and by $\log|a|$.
\end{es}

\section*{Acknowledgements}
This work made use of the assistance of the artificial intelligence models Claude Opus 5.6 and GPT-6.2, employed interactively during the research. The author takes full responsibility for the content of the paper.

\end{document}